\documentclass[11pt,a4paper,reqno]{amsart}

\usepackage[a4paper,
            textwidth=15.5cm,
            textheight=23cm,
            hcentering,
            vcentering,
            headheight=14pt,
            headsep=0.6cm,
            footskip=1.1cm]{geometry}

\usepackage[T1]{fontenc}
\usepackage[utf8]{inputenc}
\usepackage{amsmath,amsthm,amscd}
\usepackage{mathtools}
\usepackage[scaled=0.97]{newpxtext}
\usepackage[scaled=0.97]{newpxmath}
\usepackage{microtype}
\IfFileExists{stmaryrd.sty}{\usepackage{stmaryrd}}{}                 

\usepackage{array,booktabs,graphicx}
\usepackage{caption}
\usepackage{verbatim}
\usepackage{enumitem}
\usepackage{xcolor}
\definecolor{linkblue}{RGB}{0,51,128}
\usepackage[colorlinks=true,
            linkcolor=linkblue,
            citecolor=linkblue,
            urlcolor=linkblue,
            pdfusetitle,
            bookmarksnumbered]{hyperref}
\usepackage[nameinlink,capitalize,noabbrev]{cleveref}

\newcommand{\keepstatement}{%
  \interlinepenalty=10000
  \postdisplaypenalty=10000
}
\AtBeginEnvironment{mainresult}{\keepstatement}
\AtBeginEnvironment{maincorollary}{\keepstatement}
\AtBeginEnvironment{theorem}{\keepstatement}
\AtBeginEnvironment{corollary}{\keepstatement}
\AtBeginEnvironment{lemma}{\keepstatement}
\AtBeginEnvironment{proposition}{\keepstatement}
\numberwithin{equation}{section}

\theoremstyle{plain}
\newtheorem{theorem}{Theorem}[section]
\newtheorem{proposition}[theorem]{Proposition}
\newtheorem{lemma}[theorem]{Lemma}
\newtheorem{corollary}[theorem]{Corollary}
\newtheorem{mainresult}{Theorem}
\newtheorem{maincorollary}[mainresult]{Corollary}

\theoremstyle{definition}
\newtheorem{example}[theorem]{Example}
\theoremstyle{remark}
\newtheorem*{remark}{Remark}

\newcommand{\fm}{\mathfrak m}
\newcommand{\R}{\mathbb R}
\newcommand{\Q}{\mathbb Q}
\newcommand{\C}{\mathbb C}
\newcommand{\Z}{\mathbb Z}

\newcommand{\F}{\mathbb F}
\newcommand{\Pj}{\mathbb P}
\DeclareMathOperator{\Fvol}{Fvol}
\DeclareMathOperator{\vol}{vol}
\newcommand{\nvol}{\widehat{\vol}}
\DeclareMathOperator{\fpt}{fpt}
\DeclareMathOperator{\lct}{lct}
\DeclareMathOperator{\ord}{ord}
\DeclareMathOperator{\Spec}{Spec}
\DeclareMathOperator{\Supp}{Supp}
\DeclareMathOperator{\divi}{div}
\DeclareMathOperator{\gr}{gr}
\newcommand{\sig}{\mathsf{s}}

\setlist[enumerate]{label=(\arabic*),leftmargin=2em,itemsep=2pt,topsep=5pt}
\hypersetup{
  pdftitle={Normalized volumes and reduction modulo primes},
  pdfauthor={Tran Nam Trung and Hoang Le Truong}
}
\title{Normalized volumes and reduction modulo primes}
\author[T.N.Trung]{Tran Nam Trung}
\address{Institute for Artificial Intelligence, VNU University of Engineering and Technology, Hanoi, Vietnam}
\email{tntrung@vnu.edu.vn}

\author[H.L.Truong]{Hoang Le Truong}
\address{Institute for Artificial Intelligence, VNU University of Engineering and Technology, Hanoi, Vietnam}
\email{hltruong@vnu.edu.vn, truonghoangle@gmail.com}

\thanks{The author used ChatGPT (OpenAI) for drafting, revision and
computational checks, and to help develop the arguments for Galois
descent and for cubic cones in odd characteristic. The author takes
responsibility for the content of the paper.}
\date{}

\begin{document}

\begin{abstract}
Let $x\in(X,\Delta)$ be a complex klt singularity with real boundary.
We prove the conjecture of Li, Liu and Xu that the Frobenius volumes
of its reductions tend to its normalized volume as the residue
characteristic tends to infinity. On a fixed dense open subset of the
base, the convergence is uniform and each Frobenius volume is at most
the normalized volume. The same statements hold over the finite
residue fields. For each prescribed error, ideals of uniformly bounded
colength suffice to approximate the Frobenius volumes.

We deduce a lower bound for the $F$-signature. For a log Fano pair
of dimension $n$ with rational boundary and stability threshold
$\delta$, we prove the sharp bound
$\liminf_{p\to\infty}\alpha_F\ge\min\{1,\delta\}/(n+1)$
and give sharp bounds for the volume ratio of its cone.
At the vertex of the cone over a smooth cubic fourfold,
$e(I)\fpt(I)^5\ge729$ for every $\fm$-primary ideal $I$ of order at
most $b_0$, provided the characteristic is sufficiently large in terms
of $b_0$ alone.
\end{abstract}
\maketitle

\setlength{\abovedisplayskip}{5.3pt plus 2.25pt minus 1.5pt}
\setlength{\belowdisplayskip}{\abovedisplayskip}
\setlength{\abovedisplayshortskip}{1.4pt plus 1.5pt minus 0.7pt}
\setlength{\belowdisplayshortskip}{3.5pt plus 2pt minus 1.2pt}
\vspace{-1.5\baselineskip}

\section{Introduction}

The normalized volume of a Kawamata log terminal (klt) singularity of
dimension $d$ is the infimum of $e(\mathfrak a)\lct(\mathfrak a)^d$
over ideals $\mathfrak a$ primary to the maximal ideal. Reduce the
singularity modulo a prime $p$ and replace the log canonical threshold
by the $F$-pure threshold. Does the new infimum tend to the original one
as $p$ tends to infinity?

Li, Liu and Xu conjectured that it does \cite[Conjecture~6.19]{r24}.
We prove this for klt pairs with real boundary.

Let $x$ be a closed point of a complex klt pair $(X,\Delta)$ of
dimension $d\ge1$, where $\Delta$ is effective and $K_X+\Delta$
is $\R$-Cartier. Write $\fm_x$ for the maximal ideal of
$\mathcal O_{X,x}$. By Li's definition \cite{r20} and Liu's formula
\cite[Theorem~27]{r21},
\begin{equation}\label{eq:nvol}
 \nvol(x,X,\Delta)=\inf_v A_{X,\Delta}(v)^d\vol(v)
 =\inf_{\sqrt{\mathfrak a}=\fm_x}e(\mathfrak a)\lct_{X,\Delta}(\mathfrak a)^d.
\end{equation}
Here $v$ runs over real valuations centred at $x$ with finite log
discrepancy $A_{X,\Delta}(v)$. The valuation ideals
$\mathfrak a_m(v)=\{f\in\mathcal O_{X,x}:v(f)\ge m\}$ determine its
volume by
\[
 \vol(v)=\lim_{m\to\infty}\frac{d!}{m^d}
                 \ell(\mathcal O_{X,x}/\mathfrak a_m(v)).
\]
In the second infimum $e$ denotes Hilbert--Samuel multiplicity and
$\lct$ the log canonical threshold. For real coefficients see
\cite[Theorem~2.6]{r24}, \cite[Lemma~2.13]{r13} and
\cite[Remark~5.2]{r4}.

For a strongly $F$-regular local pair $(R,B)$ of dimension $d$ in
characteristic $p>0$, with maximal ideal $\fm$, put
\begin{equation}\label{eq:Fvol}
 V(R,B)=\Fvol(R,B)=\inf_{\sqrt I=\fm}e(I)t(I)^d,\qquad
 t(I)=\fpt_{R,B}(I).
\end{equation}
We call $V(R,B)$ the Frobenius volume, extending
\cite[Definition~6.17]{r24} to pairs. The $F$-pure threshold $t(I)$
measures how large a power of $I$ can occur in a Frobenius splitting
(Section~\ref{subsec:splittings}). We omit $B$ when it is zero.
At a smooth point with zero boundary both volumes are $d^d$
\cite{r7,r34}.

Choose a model of $(x\in X,\Delta)$ over $S=\Spec A$, where
$A\subset\C$ is a finitely generated $\Z$-algebra. We spread out the
point as a section, the components of the boundary with their
coefficients, and a local expression for $K_X+\Delta$ as a real linear
combination of principal divisors. For a closed point $s$ of $S$, let
$p_s$ be its residue characteristic. Write $(R_s,B_s)$ for the local
pair at the section on the geometric fibre and $\fm_s$ for its maximal
ideal.

\begin{mainresult}[Li--Liu--Xu conjecture]\label{thm:A}
There is a dense open subset $S^\circ\subseteq S$ on which all the
pairs $(R_s,B_s)$ are strongly $F$-regular. For every $\epsilon>0$
there is a number $p_0(\epsilon)$ such that
\begin{equation}\label{eq:comparison}
 \bigl|\Fvol(R_s,B_s)-\nvol(x,X,\Delta)\bigr|<\epsilon
\end{equation}
for every closed point $s\in S^\circ$ with $p_s>p_0(\epsilon)$.
We may choose $S^\circ$ so that
\[
 \Fvol(R_s,B_s)\le\nvol(x,X,\Delta)
\]
for every closed point $s\in S^\circ$.
\end{mainresult}

The open set $S^\circ$ is independent of $\epsilon$. We take all
limits as $p_s\to\infty$ over the closed points of such a fixed open
set. By Corollary~\ref{cor:descent}, Theorem~\ref{thm:A} and
Corollary~\ref{cor:B} below also hold over the finite residue fields.

Theorem~\ref{thm:A} gives the equality in \cite[(9)]{r38}, answering
Xu and Zhuang's question on comparability up to constants depending
only on $d$ \cite[Problem~46]{r38}. As they noted, a similar infimum
for a local alpha invariant need not commute with reduction
\cite[item~51]{r38}. Pande \cite{r28} has announced joint work with
Y.~Liu on the comparison in dimension two and a Frobenius version
of Tian's criterion.

For a fixed $\fm_x$-primary ideal and rational $\Delta$, reduction
preserves multiplicity and the $F$-pure threshold tends to the log
canonical threshold (Lemma~\ref{lem:fixed}, cf.~\cite{r17,r33,r34}).
The open set may depend on the ideal and the error. To get the exact
upper bound for real $\Delta$, we specialize all the ideals of a
minimizing valuation at once (Proposition~\ref{prop:onesided}).

For the lower bound we must allow the ideal to vary with the prime.
Even when the product in \eqref{eq:Fvol} is fixed, the colength can
be arbitrarily large, as one sees by taking powers. Our main estimate is
\[
 0\le \inf_{\fm_s^D\subseteq I\subseteq\fm_s} e(I)t(I)^d
             -V(R_s,B_s)\le C D^{-1/(d+1)}\qquad(D\ge1).
\]
Here $C$ is independent of $D$ and of the geometric closed fibre over a
dense open set (Theorem~\ref{thm:approx}). If $\Delta=0$ and a punctured
neighbourhood of $x$ is smooth, we can replace the last bound by $C/D$.

Put $V_0=\nvol(x,X,\Delta)$. For fixed $D$ we parametrize the
ideals by matrices. Suppose $\Delta$ is rational. If the matrices
giving values below $V_0-\epsilon$ project densely to the base, some component
of their closure dominates it. Its generic matrix gives a single ideal,
contradicting Lemma~\ref{lem:fixed}. We then approximate $\Delta$
from above by rational boundaries and use constructibility of the
normalized volume to obtain uniform convergence.

To prove the estimate, we first show that in \eqref{eq:Fvol} it
suffices to use ideals invariant under all formal automorphisms
preserving each component of $B$. We minimize a quadratic function on
filtrations of a finite splitting quotient. In a common adapted basis
for two minimizers, strict convexity forces them to agree. Uniqueness
gives invariance and allows us to descend the ideals to the residue
field (Section~\ref{sec:filtrations}).

For an invariant ideal $H$ and a power $Q$ of $p$, put
$J=\{g\in R:g^Q\in H\}$. Formal changes of coordinates give
\[
 c^QH\subseteq J^{[Q]}\subseteq H,
\]
where $c\ne0$ is independent of $H$ and $Q$, and $J^{[Q]}$ is the
ideal generated by the $Q$th powers of elements of $J$. Taking $H$
to be a suitable power of $I$, we use the first inclusion to bound
the multiplicity of $J+\fm^D$ and the second to bound its threshold
(Section~\ref{sec:multiplier}).

Liu and Pande \cite[Question~7.2]{r25} asked for a lower bound for
the $F$-signature of the reductions in terms of the normalized volume.
We write $\sig(R,B)$ for the $F$-signature of a pair \cite{r5}.

\begin{maincorollary}\label{cor:B}
In Theorem~\ref{thm:A}, after shrinking $S^\circ$ if necessary,
\[
 \frac{V_0}{d!\,d^d}\le\liminf_{p_s\to\infty}\sig(R_s,B_s)
 \le\limsup_{p_s\to\infty}\sig(R_s,B_s)\le\frac{V_0}{d!}.
\]
\end{maincorollary}

For $\Delta=0$ this answers \cite[Question~7.2]{r25} with
$c(d)=1/(d!\,d^d)$ and the lower limit in place of the limit.
The existence of the limit is a separate question. Zhuang
\cite[Conjecture~6.15 of the preprint]{r39} predicts the lower bound
$V_0/d^d$. The factor $d!$ comes from comparing multiplicity with
colength.

Carvajal-Rojas, Schwede and Tucker \cite[Question~5.9]{r6} asked
whether the $F$-signatures stay bounded away from zero. For $\Delta=0$,
Li, Liu and Xu \cite[Theorem~6.18 and Remark~6.20]{r24} deduced this
from their conjecture. Following \cite{r35,r25}, Ajit and Apsley
\cite{r1} and Luo and Polstra \cite{r26} proved uniform positivity
for singularities of klt type.

For cones, Theorem~\ref{thm:A} gives a criterion for $K$-semistability.
Let $(Y,\Delta)$ be a complex klt log Fano pair of dimension $n\ge1$
with rational boundary. Choose a positive
integer $r$ such that $L=-r(K_Y+\Delta)$ is a very ample Cartier
divisor whose section ring is generated in degree one. Write
$o\in(C,B)$ for the vertex of the affine cone with its induced
boundary. Put
\[
 d=n+1,\qquad W=(-K_Y-\Delta)^n,\qquad
 \Theta=\frac{r\,\nvol(o,C,B)}{W}.
\]
The degree valuation has log discrepancy $1/r$ and volume $r^nW$.
Its normalized volume is therefore $W/r$. For the reductions
$(R_s,B_s)$ at the vertex, Theorem~\ref{thm:A} and
\cite[Theorem~4.2]{r24} give
\begin{equation}\label{eq:ratio}
 (Y,\Delta)\text{ is }K\text{-semistable}
 \quad\Longleftrightarrow\quad
 \lim_{p_s\to\infty}\frac{r\Fvol(R_s,B_s)}{W}=\Theta=1 .
\end{equation}

In Pande's normalization \cite[Definitions~3.4 and~5.2 of the preprint]{r27},
$\alpha_F(Y_s,\Delta_s)$ is the infimum of $rb\,\fpt_{R_s,B_s}((f))$
over all $b\ge1$ and all nonzero sections $f$ of $bL_s$. Testing
the Frobenius volume on $(f^a)+\fm_s^D$ and varying $D/(ab)\ge1$
gives a bound independent of $b$.

Fujita and Odaka \cite[Theorem~3.5]{r11} proved that the classical
alpha invariant of a $K$-semistable $\Q$-Fano $n$-fold is at least
$1/(n+1)$. On the diagonal cubic surface it is $2/3$, whereas
$\alpha_F$ tends to $1/2$ \cite[Remark~5.14 and Example~6.7 of the preprint]{r27}.
The lower bound $1/(n+1)$ still holds in the limit. More generally, let
$\delta(Y,\Delta)$ be the stability threshold
(see Section~\ref{subsec:ratio-val} and \cite{BJ,BLZ}) and put
\[
 x=\min\{1,\delta(Y,\Delta)\}.
\]

\begin{mainresult}\label{thm:C}
Let $(Y,\Delta)$ be a complex klt log Fano pair of dimension $n\ge1$
with rational boundary. On a fixed dense open subset of any model
the geometric closed fibres are globally $F$-regular and satisfy
\[
 \liminf_{p_s\to\infty}\alpha_F(Y_s,\Delta_s)\ge\frac{x}{n+1}.
\]
The bound is sharp for every rational $0<x\le1$.
\end{mainresult}

For $x<1$ a theorem of Liu, Xu and Zhuang \cite{LXZ} allows us
to increase the boundary until the pair is $K$-semistable. This
reduces Theorem~\ref{thm:C} to the case $x=1$.

How far can $\Theta$ be from one when $x<1$? For these cones
Zhuang \cite[Lemma~3.12 and Remark~3.13]{Zratio} proved
\[
 x^d\le\Theta\le C_dx.
\]
We obtain sharp bounds in both directions.

\begin{mainresult}\label{thm:D}
For the cone over $(Y,\Delta)$ defined above, with $d=n+1$ and
$x=\min\{1,\delta(Y,\Delta)\}$, we have
\[
  \bigl(d-(d-1)x\bigr)x^{d-1}\le\Theta
   \le x\left(\frac{d-x}{d-1}\right)^{d-1}.
\]
For every rational $0<x\le1$ each bound is attained by a pair on
$\Pj^{d-1}$.
\end{mainresult}

In particular $1-\Theta$ is comparable to $(1-x)^2$, with sharp
constants given in Corollary~\ref{cor:quad}. The proof of
Theorem~\ref{thm:D} is entirely in characteristic zero and is independent
of Sections~\ref{sec:filtrations} and~\ref{sec:multiplier}. It uses
Li's integral formula \cite{LiCone} and two estimates for the
distribution of vanishing orders on an Okounkov body.

On a smooth complex cubic fourfold $Y\subset\Pj^5$ with hyperplane
class $H$, we have $-K_Y\sim3H$ and $H^4=3$. Since $Y$ is
$K$-stable \cite[Corollary~1.2(1)]{r22}, the degree valuation computes
the normalized volume of the cone over $(Y,H)$
\cite[Corollary~1.5]{r23}, giving $3^5\cdot3=729$.

\begin{mainresult}\label{thm:E}
Let $Y=(F=0)\subset\Pj^5_k$ be a smooth cubic fourfold over an
algebraically closed field of characteristic $p>0$. Let $(R_F,\fm)$
be the local ring at the vertex of its affine cone.
For $p\ge3$, the ring $R_F$ is strongly $F$-regular and
$\Fvol(R_F)\le729$.
\begin{enumerate}
\item Given $\epsilon>0$, for all $p$ sufficiently large in terms of
$\epsilon$ alone we have
\[
 729-\epsilon<\Fvol(R_F),\qquad
 \alpha_F(Y)>\frac{1}{5}-\epsilon.
\]
\item For each integer $b_0\ge1$ there is a number $p_0(b_0)$ such
that for $p>p_0(b_0)$ every $\fm$-primary ideal $I$ of order
$b=\max\{j:I\subseteq\fm^j\}\le b_0$ satisfies
\[
 e(I)\fpt(I)^5\ge729.
\]
Equality holds if and only if $\overline I=\fm^b$.
\end{enumerate}
\end{mainresult}

The cubic may vary with $p$. In part~(2) we impose no bound on the
colength of $I$. For a fixed log Fano pair, the analogous statement
for its anticanonical cone, with $W/r$ in place of $729$, characterizes
$K$-semistability (Proposition~\ref{prop:criterion}).

\section{The comparison of volumes}\label{sec:comparison}

Put $V_0=\nvol(x,X,\Delta)$. On a geometric closed fibre, write
$V=V(R_s,B_s)$ and suppress the subscript $s$ in
\[
   V_D=\inf_{\fm^D\subseteq I\subseteq\fm}e(I)t(I)^d.
\]
Since every $\fm$-primary ideal contains a power of $\fm$, we have
$V_D\searrow V$. We need a choice of $D$ independent of the fibre.

\begin{theorem}\label{thm:approx}
After shrinking $S$, there is a constant $C$ such that on every
geometric closed fibre, for all $L>0$ and all integers $D\geq 1$,
\begin{equation}\label{eq:trunc}
   V\leq V_D\leq
   \left(1+\frac{dL}{D}\right)^d
   \left(V+C\frac{D^{d-1}}{L^d}\right).
\end{equation}
In particular $V_D-V=O(D^{-1/(d+1)})$ uniformly on these fibres.
If $\Delta=0$ and a punctured neighbourhood of $x$ is smooth, then
$V_D-V=O(D^{-1})$ uniformly after a further shrinking of $S$
\textup{(}Proposition~\ref{prop:isolated}\textup{)}.
\end{theorem}

For the comparison we need only uniform convergence for rational
$\Delta$. The proof of Theorem~\ref{thm:approx} is in
Section~\ref{sec:multiplier}.

\subsection{Splittings and thresholds}\label{subsec:splittings}

Let $(R,\fm)$ be a normal local domain of dimension $d\geq 1$ at a
closed point of a variety over an algebraically closed field $k$ of
characteristic $p>0$. Write $\ell$ for length and $I^{[q]}=(z^q:z\in I)$
for the Frobenius power, where $q=p^e$ and $e\geq 1$. For an effective
real divisor $B$ put
\[
   E_q=\lceil(q-1)B\rceil,\qquad
   \mathcal C_q=\operatorname{Hom}_R(F^e_*R(E_q),R).
\]
Here $R(E_q)$ consists of rational functions with poles bounded by
$E_q$. We say that $z\in R$ \emph{splits at level $q$} if the map
\[
   R\longrightarrow F^e_*R(E_q),\qquad 1\longmapsto F^e_*z
\]
has an $R$-linear left inverse. Writing $\phi(z)$ for $\phi(F^e_*z)$,
we have $\phi(a^qz)=a\phi(z)$, and $z$ splits at $q$ precisely when
$\phi(z)=1$ for some $\phi\in\mathcal C_q$.

Assume $(R,B)$ is strongly $F$-regular, so every nonzero element splits at
some level. For a nonzero proper ideal $I$, define the $F$-pure threshold
$t(I)$ via strong $F$-regularity of triples \cite[item~45]{r38}. It is
the supremum of the $r\geq 0$ such that for every $0\ne h\in R$ there are
$q$ and $z\in I^{\lceil r(q-1)\rceil}$ with $hz$ splitting at $q$.
For rational $B$, the criterion with the larger pole divisor
$\lceil qB\rceil$ in \cite[Remark~1.2(ii)]{r33} gives these splittings
by restriction.

If $z$ splits at $q$ and $w$ at $Q$, then $wz^Q$ splits at $qQ$.
Indeed, the $Q^{-1}$-linear map sending $w$ to $1$ takes
$R(E_Q+QE_q)$ into $R(E_q)$. At each height-one prime this follows
by factoring out the $Q$th power of a local generator of $R(E_q)$,
and normality gives the inclusion on $R$. Since $E_{qQ}\leq E_Q+QE_q$
even for real $B$, composition with the map sending $z$ to $1$ gives
the desired splitting.

It follows that
\begin{equation}\label{eq:threshold}
   t(I)=\sup\left\{\frac{a}{q-1}:
     \text{some }z\in I^a\text{ splits at }q\right\}.
\end{equation}
Taking $h=1$ gives one inequality. Conversely, suppose $z\in I^a$
splits at $q$ and fix $0\leq r<a/(q-1)$. For $0\ne h\in R$, choose a
level $Q$ at which $h$ splits. Iteration and composition give a
splitting of $hz^{Q(q^j-1)/(q-1)}$ at $Qq^j$, and for large $j$,
\[
 \frac{Qa(q^j-1)}{q-1}\geq\bigl\lceil r(Qq^j-1)\bigr\rceil.
\]
This proves \eqref{eq:threshold}. The strict inequality $r<a/(q-1)$
also allows $\lceil rQq^j\rceil$ on the right for large $j$, so the
convention using $\lceil rq\rceil$ gives the same threshold.

For every such $I$ and $n\geq 1$ we have $t(I^n)=t(I)/n$.
The inequality $nt(I^n)\leq t(I)$ follows from $(I^n)^a=I^{na}$. Conversely, iterating the splitting of $z$ at $q$
gives an element of $(I^n)^{\lfloor a(q^j-1)/(n(q-1))\rfloor}$ splitting
at $q^j$. Divide the exponent by $q^j-1$ and let $j$ tend to infinity
in \eqref{eq:threshold}.

Suppose $B$ is rational and $K_R+B$ is $\Q$-Cartier. Assume that its
index and the denominators of the coefficients of $B$ are prime to $p$.
Choose $e_0$ such that all these integers divide $p^{e_0}-1$. Call $q=p^{je_0}$, $j\geq 1$,
\emph{admissible}. Then $E_q=(q-1)B$ is integral, so $E_{qQ}\geq QE_q$
for every power $Q$ of $p$. Precomposing a map at $qQ$ with
$z\mapsto z^Q$ gives a map at $q$. Hence $1$ splits at every admissible
level by iterating a splitting to a common multiple of the exponents
and restricting. In \eqref{eq:threshold} we may likewise use only
admissible levels, since iteration preserves $a/(q-1)$.

\subsection{Reduction of a fixed ideal}\label{subsec:fixed}

Here and in Section~\ref{subsec:vary}, $\lim_s a_s=a$ means that for
each $\epsilon>0$ we have $|a_s-a|<\epsilon$ at every closed point of
some dense open $U_\epsilon\subseteq S$, and similarly for one-sided
bounds. Section~\ref{subsec:uniform} gives the stronger conclusion of
Theorem~\ref{thm:A}.

Adjoining coefficients to $A$ to define an ideal or a resolution
gives a dominant map $S'\to S$. By Chevalley's theorem
\cite[Tag~054K]{r32}, the image of a dense open in $S'$ contains
a dense open in $S$. Each closed point there lifts after a finite
residue field extension. The geometric pair is unchanged. Even if
the ideal depends on the lift, one lift gives an upper bound for
the infimum.

On an affine neighbourhood of the section, shrink $S$ so that the base
is regular, the family flat and the fibres geometrically integral
\cite[Tags~0559 and 0578]{r32}. We may also assume the geometric fibres
normal. Indeed, the generic fibre is geometrically normal and
Cohen--Macaulay by the klt hypothesis in characteristic zero
\cite[Theorems~5.22 and 5.10]{r19}. The complement of the open fibrewise
Cohen--Macaulay locus has constructible image missing the generic point.
By constructibility of fibre dimension we can also arrange that the
nonsmooth locus has codimension at least two in every fibre. Serre's
criterion then gives normality.

On the relative smooth locus, extend the chosen expression for
$K_X+\Delta$ as a real linear combination of principal divisors by
taking the closures of the prime divisors in the generic identity,
with their coefficients. These closures are Cartier there by regularity.
After shrinking $S$ they are flat with geometrically reduced fibres of
pure codimension one, distinct closures meet in fibrewise codimension
at least two, and the rational functions restrict to nonzero rational
functions on each fibre. Removing the closures of the images of the
vertical components gives the identity on the relative smooth locus,
hence on each normal fibre since the complement has codimension at least
two. The same description holds over any locally closed subscheme of $S$.

For rational $\Delta$, take a local equation for a Cartier multiple of
$K_X+\Delta$ and exclude primes dividing this multiple or the coefficient
denominators. By \cite[Corollary~3.4]{r33} the reductions are strongly
$F$-regular on a dense open.

Let $R$ be the local ring at the section over the finite residue
field $k$. For a finite extension $k'/k$, the ring $R\otimes_k k'$
is local since the point is $k$-rational. Perfection gives an
isomorphism for every $R$-module $M$,
\[
 (F^e_*M)\otimes_k k'\longrightarrow F^e_*(M\otimes_k k'),
 \qquad (F^e_*m)\otimes b\longmapsto F^e_*(m\otimes b^q).
\]
Each height-one prime pulls back with multiplicity one on each
branch by \'etaleness, so both roundings commute with pullback.
Divisorial modules commute with base change by reflexivity and the
height-one description, and the modules of maps do so by flatness.

For $0\ne z\in R\otimes_k k'$, geometric integrality gives a nonzero
norm. Extend a splitting of the norm and precompose with multiplication
by the product of the other conjugates to split $z$. Every nonzero element
over $\overline k$ descends to a finite extension, and its splitting extends
further. If \cite{r33} uses a different model, pass to a common model
on which the pairs agree and project back to $S$.

\begin{lemma}\label{lem:fixed}
Let $\mathfrak a$ be an $\fm_x$-primary ideal included in the model.
Suppose that $(R_s,B_s)$ is strongly $F$-regular on a dense open.
After shrinking the base,
\[
   e(\mathfrak a_s)=e(\mathfrak a),\qquad
   \fpt_{R_s,B_s}(\mathfrak a_s)\leq\lct_{X,\Delta}(\mathfrak a).
\]
For rational $\Delta$ one has
\begin{equation}\label{eq:fixed}
   \lim_s\fpt_{R_s,B_s}(\mathfrak a_s)=\lct_{X,\Delta}(\mathfrak a).
\end{equation}
\end{lemma}

\begin{proof}
\emph{Multiplicity.}
Choose a reduction $J$ of $\mathfrak a$ with $d$ generators and fix
$h,N$ such that $\mathfrak a^{h+1}=J\mathfrak a^h$ and $\fm_x^N\subseteq J$.
Both relations spread after clearing denominators that are units at
the section. Modulo $\fm_s^N$, the rank of a finite matrix determines
the colength of $J_s$, hence it is constant on a dense open. The local
rings are Cohen--Macaulay by the klt hypothesis in characteristic zero
and strong $F$-regularity on the fibres. Thus
\[
   e(\mathfrak a_s)=e(J_s)=\ell(R_s/J_s)
   =\ell(\mathcal O_{X,x}/J)=e(\mathfrak a).
\]

\emph{The upper bound.}
Choose a log resolution $\pi:Y\to X$ of the pair and the ideal with a
prime divisor $E$ computing $\lct_{X,\Delta}(\mathfrak a)$. Write
$\mathfrak a\mathcal O_Y=\mathcal O_Y(-F)$ and
$K_Y+\Gamma=\pi^*(K_X+\Delta)$. Spread out the resolution, both
identities and the factorization of $\pi|_E$ through its centre $x$,
using the chosen principal divisors for the real pullback. After
enlarging the field of definition and shrinking the base, $E_s$ is
nonempty, geometrically integral and maps to the section.

The maps
$\pi_s$ remain proper and birational, and the simple normal crossings
strata remain smooth of the expected dimensions. In particular
\[
   \ord_{E_s}(\mathfrak a_s)=\ord_E(\mathfrak a),\qquad
   A_{X_s,B_s}(E_s)=A_{X,\Delta}(E).
\]

Put $U_s=\Spec R_s$. Suppose $\phi\in\mathcal C_q$ sends
$z\in\mathfrak a_s^a$ to $1$. The map $\psi:F^e_*R_s\to R_s$ given by
$\psi(w)=\phi(zw)$ defines an effective rational divisor $D_\psi$ with
$(q-1)(K_{U_s}+D_\psi)\sim 0$ \cite[Theorem~3.11]{r29}. We have
\[
   D_\psi\geq B_s+\frac{\divi(z)}{q-1}.
\]
Indeed, at a prime divisor $P$ on $U_s$ let $D$ be the local ring,
$\varpi$ a uniformizer and $b$ the coefficient of $P$ in
$E_q=\lceil(q-1)B_s\rceil$. For a generator $T$ of
$\operatorname{Hom}_D(F^e_*D,D)$ over $F^e_*D$, write
$\phi(w)=T(cw)$ on $F^e_*D$. Since $\phi$ extends to
$F^e_*(\varpi^{-b}D)$, the map $w\mapsto T(c\varpi^{-b}w)$ takes $D$
into $D$. Thus $c\varpi^{-b}\in D$ and
\[
   (q-1)\operatorname{coeff}_P D_\psi
    =\ord_P(c)+\ord_P(z)\geq b+\ord_P(z).
\]
Since $\psi(1)=1$, the map gives a splitting for $D_\psi$. Hence
$(U_s,D_\psi)$ is sub-log canonical by \cite[Corollary~2.15]{r9}, cf.~\cite{r16}.

The effective $\R$-Cartier divisor $D_\psi-B_s-\divi(z)/(q-1)$
has effective pullback. Indeed, write it locally as a real combination
of principal divisors. Vanishing outside its support imposes rational
linear equations. In their solution space, choose a small simplex
with rational vertices containing the given point and keeping all
coefficients along the support positive. Thus the divisor is a convex combination of
effective $\Q$-Cartier divisors. It follows that
\[
   0\leq A_{U_s,D_\psi}(E_s)
   \leq A_{U_s,B_s}(E_s)-\frac{a\ord_{E_s}(\mathfrak a_s)}{q-1}.
\]
Dividing by $\ord_{E_s}(\mathfrak a_s)>0$ and using
\eqref{eq:threshold} gives
$t(\mathfrak a_s)\leq A_{X,\Delta}(E)/\ord_E(\mathfrak a)
=\lct_{X,\Delta}(\mathfrak a)$.

\emph{The lower bound.}
Assume $\Delta$ is rational and take $r\in\Q$ with
$0<r<\lct_{X,\Delta}(\mathfrak a)$.
Choose an integer $b>r$ and a general linear combination $h$ of
generators of $\mathfrak a^b$. Write $\divi(\pi^*h)=bF+M$, with $M$
general in a base point free linear system. Near the fibre over $x$
all coefficients of $\Gamma+rF$ are less than one. By Bertini's
theorem $M$ is smooth and meets the strata transversely. Since $r/b<1$,
$\Gamma+rF+(r/b)M$ has simple normal crossings and coefficients less
than one there. Hence $(X,\Delta+(r/b)\divi(h))$ is klt near $x$.

By \cite[Corollary~3.4]{r33} the enlarged pair has strongly $F$-regular
reductions on a dense open. Exclude primes dividing the denominator of
$r/b$. On each remaining fibre, iterate a splitting of $1$ for this pair
to a level $q$ admissible for $B_s$ with $m=r(q-1)/b$ integral, taking
a suitable multiple of the original Frobenius exponent. The enlarged
divisorial module is $h_s^{-m}R_s((q-1)B_s)$. Precomposing the
splitting with multiplication by $h_s^{-m}$ splits
$h_s^m\in\mathfrak a_s^{r(q-1)}$ for $B_s$. Thus $t(\mathfrak a_s)\geq r$
on this open. Letting $r$ approach the threshold proves \eqref{eq:fixed}.
\end{proof}

\subsection{Allowing the ideal to vary}\label{subsec:vary}

Suppose $\Delta$ is rational and fix $D\geq 1$. We claim that
\begin{equation}\label{eq:boundedlower}
   \liminf_s V_D(R_s,B_s)\geq V_0.
\end{equation}
Matrices suffice to parametrize the ideals defining $V_D$.
For a related use of relative Hilbert schemes see \cite{r3}. In affine
coordinates centred at the section, the monomials $m_1,\ldots,m_N$ of
degrees $1$ through $D-1$ span $\fm_s/\fm_s^D$. Lifting a basis of
$I/\fm_s^D$ and adding zero rows gives
\[
   I=\fm_s^D+\left(\sum_{j=1}^N a_{ij}m_j:1\leq i\leq N\right).
\]
These matrices form an affine space over $S$, with the empty matrix
for $D=1$.

If \eqref{eq:boundedlower} fails, the matrices with value below
$V_0-\epsilon$ for some fixed $\epsilon>0$ project densely to $S$.
They are closed points since their entries lie in finite extensions
of finite fields. Some irreducible component $Z$ of their closure
dominates $S$. Give $Z$ its reduced structure. Away from the other
components these points are dense in $Z$.

The universal matrix gives a single ideal over $Z$. Since $\C$ has
infinite transcendence degree over $\operatorname{Frac} A$, we can embed
the function field of $Z$ in $\C$ over $\operatorname{Frac} A$. The
resulting ideal on the complex germ is $\fm_x$-primary, hence has value
at least $V_0$ in \eqref{eq:nvol}. Lemma~\ref{lem:fixed} gives values
greater than $V_0-\epsilon$ on a dense open of $Z$, a contradiction.

\begin{lemma}\label{lem:real}
On a dense open subset of $S$, all geometric closed fibres are strongly
$F$-regular at the section. In the sense of Section~\ref{subsec:fixed},
\[
   \lim_s\Fvol(R_s,B_s)=V_0.
\]
\end{lemma}

\begin{proof}
Once we know strong $F$-regularity on a dense open, the upper
bound follows for any $\Delta$. Choose an ideal with value below
$V_0+\epsilon$ in \eqref{eq:nvol}. Adjoin its coefficients, apply
Lemma~\ref{lem:fixed} and project back to $S$.

For rational $\Delta$, Section~\ref{subsec:fixed} gives strong
$F$-regularity. Choose $D$ by Theorem~\ref{thm:approx} with
$V_D-V<\epsilon/2$. Then \eqref{eq:boundedlower} gives
$V_D>V_0-\epsilon/2$ after shrinking, so $V>V_0-\epsilon$.

For real $\Delta$ we approximate the boundary from above. Take $G=\divi(h)$ for a
nonzero regular function $h$ vanishing at $x$ and on $\Supp\Delta$.
Choose $\gamma>0$ such that $(X,\Delta+\gamma G)$ is klt near $x$.
For $0<\eta<\gamma$ there is a rational boundary $\Delta'$ with
\[
    \Delta\leq\Delta'\leq\Delta+\eta G,\qquad
    K_X+\Delta'\text{ is }\Q\text{-Cartier}.
\]
Indeed, expressing $K_X$ plus a divisor supported on $G$ in terms of
the chosen principal divisors and $G$ imposes rational affine equations
on the two sets of coefficients. At $\Delta+(\eta/2)G$ the inequalities
are strict on every component of $G$, so a nearby rational solution
suffices.

By effectivity of pullbacks as in Lemma~\ref{lem:fixed}, every prime
divisor $E$ over the germ satisfies
\[
   A_{X,\Delta'}(E)\geq A_{X,\Delta}(E)-\eta\ord_E(G)
      \geq (1-\eta/\gamma)A_{X,\Delta}(E).
\]
Thus $(X,\Delta')$ is klt near $x$, and applying this bound to each
threshold in \eqref{eq:nvol} gives
$\nvol(x,X,\Delta')\geq (1-\eta/\gamma)^dV_0$. After adjoining the
necessary coefficients, the reductions $B_s$ and $B'_s$ of $\Delta$
and $\Delta'$ satisfy $B_s\leq B'_s$ on a dense open. Splittings for
$B'_s$ restrict to $B_s$, giving strong $F$-regularity and hence the
upper bound. For the lower bound we obtain
\[
 \begin{aligned}
 \liminf_s\Fvol(R_s,B_s)
   &\geq \lim_s\Fvol(R_s,B'_s)\\
   &=\nvol(x,X,\Delta')\geq (1-\eta/\gamma)^d V_0.
 \end{aligned}
\]
For each $\eta$, project back to $S$ as in Section~\ref{subsec:fixed}
and then let $\eta$ tend to zero.
\end{proof}

\subsection{Uniformity in the residue characteristic}\label{subsec:uniform}

To make the open set in Lemma~\ref{lem:real} independent of $\epsilon$,
we apply the lemma to subfamilies of constant complex volume.

\begin{lemma}\label{lem:uniform}
Let $T$ be an integral scheme of finite type and dominant over
$\Spec\Z$. Let $\mathcal X\to T$ be a flat separated morphism of finite
type with a section and geometrically integral normal fibres of
dimension $d$. On the relative smooth locus let
$\mathcal B=\sum b_i\mathcal B_i$, where $b_i\geq 0$ and the
$\mathcal B_i$ are effective Cartier divisors flat over $T$. On each
geometric fibre assume that their closures are reduced of pure
codimension one and that no two have a common component. Their weighted
sum defines the boundary on that fibre. Assume also that, near the
section, a fixed expression for $K_{\mathcal X/T}+\mathcal B$ as a real
linear combination of principal divisors on the relative smooth locus
restricts to the corresponding identity on every geometric fibre.

Suppose that every complex fibre is klt at the section with normalized
volume $v$. For each $\epsilon>0$, all closed points $s\in T$ of
sufficiently large residue characteristic satisfy
\[
   (R_s,B_s)\text{ is strongly }F\text{-regular}
   \qquad\text{and}\qquad
   |\Fvol(R_s,B_s)-v|<\epsilon.
\]
\end{lemma}

\begin{proof}
Let $W$ consist of the closed points where either assertion fails.
If their residue characteristics are unbounded, some component of
$\overline W$ dominates $\Spec\Z$, since the finitely many vertical
components lie over finitely many primes. Take a nonempty reduced affine
open $Z$ of a dominating component disjoint from the others. Then
$W\cap Z$ is dense in $Z$.

Embed the function field of $Z$ in $\C$. The resulting germ has volume
$v$. The relative smooth locus and its flat divisors restrict to $Z$,
with the original fibrewise boundaries and divisor identity by
hypothesis. After a finite extension of the function field, spread out
the individual geometric components of the generic boundary and shrink
the new base so that their weighted sum agrees with the given one.
Applying Lemma~\ref{lem:real} and projecting back as in
Section~\ref{subsec:fixed} gives a dense open in $Z$ disjoint from $W$,
a contradiction.
\end{proof}

\begin{proof}[Proof of the convergence in Theorem~\ref{thm:A}]
By Section~\ref{subsec:fixed} and Lemma~\ref{lem:uniform}, it remains
to find a dense open in $S$ over which all complex germs are klt of
volume $V_0$.

Write $S_{\Q}$ and $S_{\C}$ for the base changes to $\Q$ and $\C$.
Shrink $S$ so that $S_{\Q}$ is smooth. The family over $S_{\C}$ is flat
with geometrically integral normal fibres, hence has normal total space.
The divisor identity on the relative smooth locus makes the relative
canonical divisor plus the boundary $\R$-Cartier. No fibre lies in the
boundary.

Take a log resolution over $\operatorname{Frac} A$. Extension to $\C$
preserves its discrepancies. Spread out the resolution, the pullback
formula and the simple normal crossings divisor over an open of
$S_{\Q}$. After shrinking, the strata are smooth over the base and each
fibre inherits a log resolution. The images of components of the
crepant pullback boundary with coefficient at least one miss the generic
section. By properness they miss the section on every fibre after
shrinking, so all complex germs are klt. For each closed subset removed
from $S_{\Q}$, remove its closure in $S$.

We now have an $\R$-Gorenstein family of klt singularities in the sense of
\cite[Definition~2.25]{r13}. By \cite[Theorem~3.5]{r13} on each
component of the smooth base $S_{\C}$, the locus where the normalized
volume differs from $V_0$ is constructible. For rational boundaries
see also \cite[Theorem~1.3]{r37}.

Every complex point over the generic point $\eta$ of $S_{\Q}$ has
volume $V_0$. Indeed, any two embeddings
$\operatorname{Frac} A\hookrightarrow\C$ are conjugate under an
automorphism of $\C$ over $\Q$, by extending transcendence bases and
passing to algebraic closures. Transporting the boundary with its real
coefficients fixed preserves \eqref{eq:nvol}, since the automorphism
identifies ideals and the colengths of their powers and transports log
resolutions with all multiplicities and discrepancies.

Write the exceptional locus as the complex points of finitely many
integral locally closed subschemes of $S_{\C}$. If one dominates
$S_{\Q}$, take a nonempty affine open $W$ in it. The equations of $W$
and its map to $S_{\C}$ descend to a finitely generated subfield
$L\subset\C$ over $\Q$. Thus $W=\Spec(B\otimes_L\C)$ for a finitely
generated $L$-algebra $B$, necessarily a domain. Dominance gives an
injection $A\otimes_{\Z}\Q\to B$. Since $\C$ has infinite transcendence
degree over $L$, an embedding $\operatorname{Frac} B\hookrightarrow\C$
over $L$ gives a complex point of $W$ over $\eta$, a contradiction.

Remove the proper closures of these images in $S$ and intersect with
the open of strong $F$-regularity in Lemma~\ref{lem:real}. On the
resulting $S^\circ$ every complex fibre has volume $V_0$, and
Lemma~\ref{lem:uniform} gives \eqref{eq:comparison}.
\end{proof}

\begin{remark}
The convergence holds over any algebraically closed field of
characteristic zero. Indeed, extending such a field preserves the
infimum in \eqref{eq:nvol}. An ideal over the smaller field retains its
multiplicity and threshold. Conversely, a primary ideal in
\eqref{eq:nvol} over the larger field contains a power of the maximal
ideal, so finitely many coefficients define it. Spread out the ideal,
a reduction and a log resolution over a finitely generated algebra over
the smaller field. On a nonempty open, multiplicity is constant by the
length calculation in Lemma~\ref{lem:fixed}, and the resolution has
constant multiplicities and discrepancies. A closed point realizes both
invariants over the smaller field.

Given a model over $A$, embed the algebraic closure of
$\operatorname{Frac} A$ in $\C$, keeping the real boundary coefficients
fixed. The two germs then have the same normalized volume, and their
reductions are the geometric closed fibres of the same model.
\end{remark}

\subsection{Simultaneous specialization of the valuation ideals}\label{subsec:onesided}

A finite presentation of the graded ring allows us to specialize all
the valuation ideals on a single open set.

\begin{proposition}\label{prop:onesided}
In Theorem~\ref{thm:A}, after shrinking $S$, there is a constant
$C>0$ such that on every geometric closed fibre
\[
 V_D\le \left(1+\frac{C}{D}\right)^d V_0\quad(D\ge1),
 \qquad V\le V_0.
\]
More precisely, let $v$ compute $V_0$. After enlarging the base as in
Section~\ref{subsec:fixed} and shrinking it once, there are
$f_1,\ldots,f_N\in\fm_x$ with $w_i=v(f_i)>0$ and a monomial
description of $v$ inducing a valuation $v_s$ on each fibre such that,
for every real $t>0$,
\[
 \mathfrak a_t(v_s)=(f_s^\beta:w\cdot\beta\ge t),\qquad
 \ell(R_s/\mathfrak a_t(v_s))=\ell(\mathcal O_{X,x}/\mathfrak a_t(v)).
\]
In particular $\vol(v_s)=\vol(v)$.
\end{proposition}

\begin{proof}
\emph{The valuation ideals.}
Put $R=\mathcal O_{X,x}$, $\fm=\fm_x$ and $A(v)=A_{X,\Delta}(v)$.
The valuation $v$ is quasi-monomial and $\gr_v R$ is finitely
generated. For rational coefficients see \cite[Theorem~1.2]{r37}
and \cite[Theorem~1.2]{XZfg}. For real coefficients see
\cite[Theorems~3.3 and~3.4]{r13}, \cite[proof of Theorem~2.19]{Zratio}
and \cite[Theorem~2.6]{XZcone}.

Choose $f_1,\ldots,f_N\in\fm$ whose initial forms generate $\gr_v R$
over $\C$. We may include generators of $\fm$. Write $w_i=v(f_i)$,
$w_-=\min_i w_i>0$ and $w_+=\max_i w_i$. For $t\ge0$ we have
\begin{equation}\label{eq:weightideal}
 \mathfrak b_t=(f^\beta:w\cdot\beta\ge t)=\mathfrak a_t(v),
 \qquad f^\beta=\prod_i f_i^{\beta_i},\quad \beta\in\Z_{\ge0}^N.
\end{equation}
Indeed, given $0\ne g\in\mathfrak a_t(v)$, express its initial form
as a homogeneous polynomial in the initial forms of the $f_i$.
Subtracting the same polynomial in the $f_i$ leaves a remainder of
strictly larger value unless it vanishes. All values lie in the
semigroup generated by the $w_i$, which meets each bounded interval
in a finite set. By Izumi's inequality \cite[Lemma~2.14(2)]{r13},
after finitely many steps the remainder lies in
$\fm^{\lceil t/w_-\rceil}\subseteq\mathfrak b_t$. This proves the
nontrivial inclusion. For the strict inequality $w\cdot\beta>t$ the
same argument with $\fm^{\lfloor t/w_-\rfloor+1}$ gives
$\mathfrak b_{>t}=\mathfrak a_{>t}(v)$.

Take a log smooth model on which $v$ is monomial at the generic point
of a stratum $Z$ mapping to $x$. Include the support of the crepant
pullback boundary in the normal crossings divisor. Let $y_i=0$ be
local equations for the components $E_i$ through this point, with
weights $\alpha_i>0$, $1\le i\le l$. The graded ring at this point is
the polynomial ring over $K=\C(Z)$ with variables $Y_i$ of weights
$\alpha_i$. Thus
\[
 G=\gr_v R=\C[P_1,\ldots,P_N]\subseteq K[Y_1,\ldots,Y_l],
 \qquad P_i=\operatorname{in}_v(f_i).
\]
Locally we can write
\[
 f_i=\sum_{\alpha\cdot\nu\ge w_i}b_{i\nu}y^\nu,\qquad
 P_i=\sum_{\alpha\cdot\nu=w_i}(b_{i\nu}|_Z)Y^\nu
\]
with finite sums. Membership in the first monomial ideal follows
from the expansion in the completion and faithful flatness. Taking
the part of weight $w_i$ gives the second formula.

\emph{Specialization.}
Relations among the $P_i$ persist under reduction. We must rule out
new relations on the fibres. Shrink the chart so that $Z$ is affine
and the coefficients of the $P_i$ are regular on $Z$. Write
$\mathcal O(Z)=\C[z_1,\ldots,z_u]/J$. Lift the $P_i$ to
polynomials $\widetilde P_i(z,Y)$ of weight $w_i$, giving $z_j$
weight zero. Give $T_i$ weight $w_i$ and set
\[
 \mathcal I=(J,T_1-\widetilde P_1,\ldots,T_N-\widetilde P_N)
 \subseteq\C[z,Y,T].
\]
Then $\mathcal I\cap\C[T]$ is the kernel of $T_i\mapsto P_i$ in
$\mathcal O(Z)[Y]$, hence also in $K[Y]$. Take a monic Gr\"obner
basis for a block order eliminating $z,Y$. The order is independent
of the real weights. Starting with homogeneous generators gives a
homogeneous basis, since taking $S$-polynomials and reducing them
preserve homogeneity. The members $F_1,\ldots,F_h$ in $\C[T]$ form
a Gr\"obner basis of the kernel \cite[Chs.~2 and~3]{CLO}. If $F_j$
has weight $\gamma_j$, then $v(F_j(f))>\gamma_j$, so the strict
version of \eqref{eq:weightideal} gives finite expressions
\[
 F_j(f)=\sum_{w\cdot\beta>\gamma_j} c_{j\beta}f^\beta,
 \qquad c_{j\beta}\in R.
\]

As in Lemma~\ref{lem:fixed}, spread out the model and its open
isomorphism, the log smooth chart, the stratum and the discrepancy
formula. Include the expressions for the $f_i$ and $F_j(f)$ and
the equality $\fm=(f_1,\ldots,f_N)$. After enlarging and shrinking
the base, all denominators at the section are units there. Each
$Z_s$ is nonempty, smooth and integral, maps to the section and has
the same codimension as $Z$ \cite[Tags~0559, 0578 and~05F7]{r32}.
The log discrepancies of the $E_{i,s}$ are unchanged. Let $v_s$ be
the monomial valuation with weights $\alpha_i$ on this chart.

Spread out the expressions of the Gr\"obner basis in the original
generators and conversely, together with the reductions of all
$S$-polynomials to zero. Monicity preserves the leading monomials.
In each reduction the terms used remain below the least common
multiple of the two leading monomials, so Buchberger's criterion
applies on every fibre. By the block order a basis element involves
$z$ or $Y$ precisely when its leading monomial does. Thus elimination
over the geometric residue field $k$ gives
\[
 G_s=k[T]/(F_{1,s},\ldots,F_{h,s})
 \xrightarrow{\;\sim\;} k[P_{1,s},\ldots,P_{N,s}]
 \subseteq k(Z_s)[Y].
\]
The standard monomials in $T$ give bases of $G$ and $G_s$ with
the same weights.

Define $\mathfrak b_{t,s}$ and $\mathfrak b_{>t,s}$ by the monomials
of \eqref{eq:weightideal} on the fibre. Consider the graded maps
\[
 G_s\longrightarrow
 \bigoplus_\gamma\mathfrak b_{\gamma,s}/\mathfrak b_{>\gamma,s}
 \longrightarrow k(Z_s)[Y].
\]
The first sends $T_i$ to the class of $f_{i,s}$. The relations hold
by the expressions for $F_j(f)$, and the map is onto since in weight
$\gamma$ we may reduce coefficients modulo $\fm_s$. The second
takes the part of weight $\gamma$ in the monomial expansion, which
is well defined since $v_s(f_{i,s})\ge w_i$. The composite sends
$T_i$ to $P_{i,s}$ and is injective by elimination. Thus the first
map is an isomorphism and the second is injective.

For $0\ne g\in R_s$ there is a largest $\gamma$ with
$g\in\mathfrak b_{\gamma,s}$, by local finiteness of the weights and
$\mathfrak b_{\gamma,s}\subseteq\fm_s^{\lceil\gamma/w_+\rceil}$.
The class of $g$ has nonzero image in weight $\gamma$, so
$v_s(g)=\gamma$. Summing dimensions in weights below $t$ gives
\begin{equation}\label{eq:spreadlength}
 \mathfrak b_{t,s}=\mathfrak a_t(v_s),\qquad
 \ell(R_s/\mathfrak b_{t,s})=\ell(R/\mathfrak a_t(v)).
\end{equation}
The open set is independent of $t$. Passing to the limit after
division by $t^d/d!$ gives $\vol(v_s)=\vol(v)$.

\emph{The numerical estimates.}
On the same chart choose rational weights $\alpha'_i\ge\alpha_i$.
The resulting monomial valuation $v'$ satisfies $v'(f_{i,s})\ge w_i$
and is a multiple of a divisorial valuation in any characteristic.
Indeed, clear denominators and blow up the intersection of two
components of weights $a\le b$. In the chart with parameters
$y_1,y_2/y_1$ the weights become $a,b-a$. If $a=b$, the residue
of $y_2/y_1$ is transcendental over the function field of the old
stratum by monomiality. The centre is therefore the generic point
of the new stratum. The sum of the positive integral weights
decreases until only one remains.
At each step the exceptional log discrepancy is the sum of the two
old log discrepancies.

If $g\in\mathfrak b_{t,s}^{\,j}$ splits at level $q$, the divisor
argument of Lemma~\ref{lem:fixed} therefore gives
\[
 jt\le v'(g)\le(q-1)A_{X_s,B_s}(v')
       =(q-1)\sum_{i=1}^l\alpha'_i A_{X,\Delta}(E_i).
\]
Letting $\alpha'_i$ decrease to $\alpha_i$ requires no further
shrinking of the base. By \eqref{eq:threshold},
\begin{equation}\label{eq:spreadthreshold}
 \fpt_{R_s,B_s}(\mathfrak b_{t,s})\le \frac{A(v)}{t}.
\end{equation}

In a monomial of weight at least $m(t+w_+)$, collect factors until
their weight first reaches $t$. Each group uses weight less than
$t+w_+$, so we can form $m$ such groups. Hence
$\mathfrak b_{m(t+w_+),s}\subseteq\mathfrak b_{t,s}^{\,m}$ and
\eqref{eq:spreadlength} gives
\[
 e(\mathfrak b_{t,s})\le\lim_{m\to\infty}\frac{d!}{m^d}
 \ell(R/\mathfrak a_{m(t+w_+)}(v))=(t+w_+)^d\vol(v).
\]
For $t=Dw_-$ we have $\fm_s^D\subseteq\mathfrak b_{t,s}\subseteq\fm_s$.
Together with \eqref{eq:spreadthreshold} this yields
\[
 V_D\le\left(1+\frac{w_+}{Dw_-}\right)^d A(v)^d\vol(v)
      =\left(1+\frac{w_+}{Dw_-}\right)^d V_0.
\]
Let $D$ tend to infinity. Both numerical bounds descend to a dense
open subset of the original base by Section~\ref{subsec:fixed}.
The valuation $v_s$ itself may depend on the lift of $s$.
\end{proof}

\section{Filtrations of the splitting quotients}\label{sec:filtrations}

Fix a strongly $F$-regular pair $(R,B)$ with real boundary as in
Section~\ref{subsec:splittings}. Summing the translates of an ideal
under formal automorphisms can lower its multiplicity and raise its
threshold. To control $e(I)t(I)^d$, we minimize
a quadratic function on filtrations of a finite quotient of $R$.
Uniqueness of the minimizer gives invariance.

\subsection{Splitting ideals and the two roundings}\label{subsec:splittingideals}

For $q=p^e>1$ put
\[
 E_q^+=\lceil(q-1)B\rceil,\qquad E_q^-=\lfloor(q-1)B\rfloor,
 \qquad \mathcal C_q^\pm=\operatorname{Hom}_R(F^e_*R(E_q^\pm),R)
\]
and define
\[
 K_q^\pm=\{z\in R:\phi(z)\in\fm\text{ for every }\phi\in\mathcal C_q^\pm\}.
\]
Precomposition with multiplication shows that $K_q^\pm$ are ideals
\cite[Definition~3.3]{r5}. Both contain $\fm^{[q]}$. We have
$\mathcal C_q=\mathcal C_q^+$ and write $K_q=K_q^+$.
An element splits at level $q$ precisely when it lies outside $K_q^+$.

Choose $0\ne w\in R$ vanishing on every component of $B$.
For every power $Q$ of $p$ we have
\begin{equation}\label{eq:splitpower}
 wK_q^+\subseteq K_q^-\subseteq K_q^+,\qquad
 (K_q^-)^{[Q]}\subseteq K_{qQ}^+ .
\end{equation}
Indeed, multiplication by $w$ takes $R(E_q^+)$ into $R(E_q^-)$ since
$E_q^+-E_q^-\le\divi(w)$, and maps in $\mathcal C_q^+$ restrict to
maps in $\mathcal C_q^-$. Finally $QE_q^-\le E_{qQ}^+$, so
$z\mapsto\phi(z^Q)$ belongs to $\mathcal C_q^-$ for every
$\phi\in\mathcal C_{qQ}^+$.

The lower rounding need not give a Cartier algebra. Take
$R=k[x]_{(x)}$, $p=2$ and $B=\frac12\divi(x)$. Then $E_2^-=0$ and
$E_4^-=\divi(x)$. The map $\psi\in\mathcal C_2^-$ with $\psi(1)=0$
and $\psi(x)=1$ satisfies $\psi^2(x^3)=\psi(x)=1$, whereas every
$\phi\in\mathcal C_4^-$ satisfies
$\phi(x^3)=x\phi(x^{-1})\in(x)$.

We use $K_q^+$ to detect splittings and the quotient
\[
 T_q=R/K_q^-
\]
to construct invariant ideals. In general take $q=p^{j!}$ for all
sufficiently large $j$. A fixed splitting of $1$ iterates to all
these levels, so both ideals are proper. Fix $h$ generators
of $\fm$. Since $\fm^{hq}\subseteq\fm^{[q]}\subseteq K_q^-$,
$T_q$ is a finite-dimensional local $k$-algebra.

In the rational case of Section~\ref{subsec:splittings} we may also
use all admissible levels. Here $E_q^-=E_q^+$ and $K_q^-=K_q^+=K_q$,
so we take $w=1$ in \eqref{eq:splitpower}. In either case $Q$ denotes
an arbitrary power of $p$.

\begin{lemma}\label{lem:rq}
For an $\fm$-primary ideal $I$ and a level $q$ in either sequence put
$r_q(I)=\max\{a\ge0:I^a\not\subseteq K_q^+\}$.
For $\fm$-primary ideals $I,J$ we have along each sequence
\begin{gather}
 t(I)=\lim_q\frac{r_q(I)}q=\sup_q\frac{r_q(I)}{q-1},
       \label{eq:rq}\\
 I^a\subseteq K_q^-\quad\Longrightarrow\quad
 t(I)\le\frac{a+d-1}{q}, \label{eq:upperrq}\\
 t(I+J)\le t(I)+t(J),\qquad t(\fm)\le d. \label{eq:sumthreshold}
\end{gather}
Moreover $t$ is unchanged under reductions, $t(I^n)=t(I)/n$
for all $n\ge1$ and $t(I^{[Q]})=t(I)/Q$ for all powers $Q$ of $p$.
\end{lemma}

\begin{proof}
By \eqref{eq:threshold}, $r_q(I)/q\le r_q(I)/(q-1)\le t(I)$.
Suppose an element of $I^a$ splits at $q_0=p^{e'}$. For $q=p^{j!}$
with $e'\mid j!$, iteration gives $r_q(I)/(q-1)\ge a/(q_0-1)$.
Taking the lower limit and then the supremum over splittings gives
$\liminf_q r_q(I)/q\ge t(I)$.

For the other sequence, fix an admissible $q_0$ and write each larger
admissible level as $q_0^j Q$ with $1\le Q<q_0$. Then $Q=1$ or $Q$
is admissible. Iterate a splitting at $q_0$ and, if $Q>1$, compose
with a splitting of $1$ at $Q$. This gives
\[
 r_{q_0^j Q}(I)\ge Q(1+q_0+\cdots+q_0^{j-1})r_{q_0}(I).
\]
Dividing by $q_0^j Q$ and letting $j\to\infty$ gives
$\liminf_q r_q(I)/q\ge r_{q_0}(I)/(q_0-1)$. This proves \eqref{eq:rq}
since admissible levels suffice in \eqref{eq:threshold}.
For zero boundary compare \cite[Proposition~3.10 and Remark~3.11]{r8}.

For any reduction $J_0$ of $I$ there is a fixed $b$ such that
$I^{j+b}\subseteq J_0^j\subseteq I^j$ for all $j\ge0$. Hence
$0\le r_q(I)-r_q(J_0)\le b$, so $t(I)=t(J_0)$ by \eqref{eq:rq}.

Choose $J_0$ with $d$ generators \cite[Ch.~8]{r15}.
If $I^a\subseteq K_q^-$, then
\[
 J_0^{(a-1)Q+d(Q-1)+1}\subseteq (J_0^a)^{[Q]}
 \subseteq K_{qQ}^+.
\]
Divide the $d$ exponents of a monomial in the generators by $Q$.
The remainders sum to at most $d(Q-1)$, so the quotients sum to
at least $a$. The second inclusion follows from
\eqref{eq:splitpower}. Thus $r_{qQ}(J_0)\le(a-1)Q+d(Q-1)$.
Divide by $qQ$ and let $qQ$ run through the later levels with $q$
fixed. This gives \eqref{eq:upperrq}.

Expanding $(I+J)^n$ gives $r_q(I+J)\le r_q(I)+r_q(J)$. For a
$d$-generated reduction $J_0$ of $\fm$, the same count as above gives
$J_0^{d(q-1)+1}\subseteq\fm^{[q]}\subseteq K_q$. Now \eqref{eq:rq}
gives \eqref{eq:sumthreshold}.

For $z\in I^Q$ we have $z^Q\in (I^{[Q]})^Q$, so $I^Q$ is integral
over $I^{[Q]}$. Applying invariance under reductions and the formula
for ordinary powers in Section~\ref{subsec:splittings} gives
$t(I^{[Q]})=t(I^Q)=t(I)/Q$.
\end{proof}

Let $\mathcal G$ be the group of continuous $k$-algebra automorphisms
of $\widehat R$ preserving the extended ideal $\mathfrak p\widehat R$
of each prime component of $B$. We call an $\fm$-primary ideal $H$
\emph{invariant} if $H\widehat R$ is stable under $\mathcal G$.

\begin{lemma}\label{lem:base}
At the levels of Lemma~\ref{lem:rq}, both $K_q^+$ and $K_q^-$ are
invariant. Thus $\mathcal G$ acts on $T_q$.
\end{lemma}

\begin{proof}
Fix either sign and suppress it. Put $M=R(E_q)$. For fixed $q$,
the filtrations by $(\fm^j)^{[q]}$ and $\fm^j$ are cofinal, so
$\widehat{F_*^eM}=F_*^e\widehat M$.

Since $F_*^eM$ is finitely
presented and completion is flat, $\mathcal C_q$ commutes with
completion. For $R$-module generators $\phi_1,\ldots,\phi_l$ of
$\mathcal C_q$, the module $F_*^eK_q$ is the kernel of
\[
 F_*^eR\longrightarrow k^l,\qquad
 F_*^ez\longmapsto\big(\phi_i(z)\bmod\fm\big)_{i=1}^l.
\]
By flatness the kernel over $\widehat R$ is $F_*^e(K_q\widehat R)$.
Compare \cite[Corollary~3.7]{r5}.

By excellence $\widehat R$ is normal, and flat base change of the
double dual makes $\widehat M$ reflexive. Thus its pole bounds in
codimension one determine $\widehat M$. A height-one prime of
$\widehat R$ contracts to zero or to a height-one prime of $R$.
Over a boundary prime $\mathfrak p$, each branch retains the
coefficient of $\mathfrak p$ in $E_q$ since
$\widehat R/\mathfrak p\widehat R$ is reduced by excellence.
All other pole bounds are zero. Thus $\mathcal G$ preserves
$\widehat M$ inside $\operatorname{Frac}\widehat R$, acts on the
completed maps by conjugation and preserves $K_q\widehat R$.
\end{proof}

\subsection{The choice of weights}\label{subsec:weights}

Suppose $K_q^+=K_q^-$. If $f_i\in I^{j_i}$ and $\prod_i f_i$ is
nonzero in $T_q$, then $\sum_i j_i\le r_q(I)\le(q-1)t(I)$.
Assigning weight $j/t(I)$ to $I^j$ thus bounds the total weight
by $q-1$. When the roundings differ, the factor $w$ in
\eqref{eq:splitpower} gives the same bound in Section~\ref{subsec:passage}.

We impose this bound on filtrations of $T_q$ without assuming
multiplicativity. Choose
\[
 P=q^{1-1/(2d)}
\]
so that $P/q\to0$ and $q^{d-1}/P^d=q^{-1/2}\to0$.
For a basis $(v_i)$ and weights $0\le w_i\le P$, set
\[
 U^a=\langle v_i:w_i\ge a\rangle,\qquad a\ge0.
\]
Call the filtration \emph{feasible} if
\begin{equation}\label{eq:feasible}
 v_{i_1}\cdots v_{i_r}\ne0\quad\Longrightarrow\quad
 \sum_{j=1}^r w_{i_j}\le q-1
\end{equation}
for every $r\ge1$, allowing repetitions. By multilinearity this is
equivalent to $U^{a_1}\cdots U^{a_r}=0$ whenever $\sum_j a_j>q-1$.
In particular, feasibility depends only on the filtration.

Among feasible filtrations we minimize the squared distance of the
weight vector from $(P,\ldots,P)$. With $\gamma_d=(d+2)!/2$ put
\begin{equation}\label{eq:Aq}
 \begin{aligned}
 A_q&=\min_U\frac{\gamma_d}{P^{d+2}}\sum_i(P-w_i)^2\\[2pt]
    &=\min_U\frac{(d+2)!}{P^{d+2}}\int_0^P
          (P-a)\operatorname{codim}_{T_q} U^a\,da .
 \end{aligned}
\end{equation}
Indeed, $v_i$ contributes $\int_{w_i}^P(P-a)\,da=(P-w_i)^2/2$
to the integral.

For example, if $R=k[x]_{(x)}$ and $B=0$, the basis
$1,x,\ldots,x^{q-1}$ over $R^q$ gives $K_q=(x^q)$. The feasible
weights $\min\{j,P\}$ on $x^j$ give
\[
 \frac{3}{P^3}\sum_{0\le j<P}(P-j)^2\longrightarrow 1=V(R,0).
\]

A basis is \emph{adapted} to a filtration if each step is spanned
by a subset of the basis. Any two finite filtrations admit a common
adapted basis. List their distinct steps as
$U_0\supset\cdots\supset U_m$ and $W_0\supset\cdots\supset W_n$,
starting at the whole space and ending at zero. Lift bases of
\[
 \frac{U_i\cap W_j}
 {(U_{i+1}\cap W_j)+(U_i\cap W_{j+1})}
 \qquad (i<m,\ j<n).
\]
By descending induction the lifts in each intersection span it.
The quotient dimensions sum to $\dim T_q$ by telescoping, so the
lifts form a basis. See \cite{r4} for interpolation of filtrations
and \cite{r18} for canonical filtrations of finite algebras.

\begin{lemma}\label{lem:unique}
There is a unique minimizing filtration in \eqref{eq:Aq}. Its steps
are ideals preserved by every $k$-algebra automorphism of $T_q$.
\end{lemma}

\begin{proof}
Taking powers in \eqref{eq:feasible} forces every unit in the basis
to have weight zero, so we may omit unit factors. Products of nonunits
vanish once their length reaches the nilpotence index of the maximal
ideal. As the basis varies, only finitely many systems of linear
inequalities can therefore occur. Each defines a compact polytope
in $[0,P]^{\dim T_q}$ containing the zero vector. The least of their
minima is attained.

Choose a common adapted basis for two minimizers. The dimensions
of the steps determine each multiset of weights, so both values in
\eqref{eq:Aq} are unchanged. The two weight vectors now satisfy
the same inequalities \eqref{eq:feasible}, making their midpoint
feasible. Strict convexity forces the vectors, hence the filtrations,
to coincide. Every $k$-algebra automorphism preserves the unique
minimizer $U$.

The steps $W^a=T_qU^a$ form a filtration with jumps among the original
weights. Commutativity gives
\[
 W^{a_1}\cdots W^{a_r}=T_q\big(U^{a_1}\cdots U^{a_r}\big).
\]
Thus $W$ is feasible. Since $U^a\subseteq W^a$, the integral in
\eqref{eq:Aq} cannot increase. Uniqueness gives $W^a=U^a$ for all $a$.
\end{proof}

\begin{proposition}\label{prop:invariant}
As $q$ tends to infinity along either sequence of Lemma~\ref{lem:rq},
\begin{equation}\label{eq:limitA}
 \lim_{q\to\infty} A_q=V(R,B)=
 \inf_{\substack{\sqrt I=\fm\\ I\ \mathrm{invariant}}}
 e(I)t(I)^d .
\end{equation}
In this infimum it suffices to take the inverse images in $R$ of
the steps $U^a$, $0<a\le P$, of the minimizing filtrations as $q$ varies.
\end{proposition}

\subsection{Multiplicity and colength}

To bound the multiplicities of the ideals obtained from the minimizing
filtration, we compare $F_*R$ with a free module of the same rank.
See \cite[\S6]{r12} and \cite[Lemma~2.2]{r30} for comparisons using
discriminants and \cite{r14} for the asymptotic form of Lech's inequality.
For a three-term asymptotic expansion of the Hilbert--Kunz multiplicity
of $I^n$ as $n\to\infty$, see \cite[Theorem~C]{TT-HK}.

\begin{lemma}\label{lem:lech}
There is a constant $C_R$ such that for every $N\ge1$ and every ideal
$\fm^N\subseteq H\subseteq\fm$ we have
\[
 e(H)\le d!\,\ell(R/H)+C_R N^{d-1}.
\]
\end{lemma}

\begin{proof}
Let $E=\operatorname{Frac}R$ and let $K$ be a purely transcendental
subfield over $k$ with $E/K$ finite. Since $k$ is perfect,
$[K:K^p]=p^d$. As $[E^p:K^p]=[E:K]$, we have $[E:E^p]=p^d$.
Lifting a generic basis of $F_*R$ gives an exact sequence
\[
 0\longrightarrow R^{p^d}\longrightarrow F_*R
 \longrightarrow C\longrightarrow 0
\]
with $\dim\Supp C\le d-1$. For $j\ge0$ put $Q=p^j$ and
$a_j=\ell(R/H^{[Q]})$. Reduction modulo $H^{[Q]}$ gives a right exact
sequence
\[
 (R/H^{[Q]})^{p^d}\longrightarrow F_*(R/H^{[pQ]})
 \longrightarrow C/H^{[Q]}C\longrightarrow0 .
\]
Since the residue field is perfect, $F_*$ preserves length. Hence
\[
 a_{j+1}\le p^d a_j+\ell(C/H^{[Q]}C).
\]
The count in Lemma~\ref{lem:rq} applied to our $h$ generators of
$\fm$ gives
\[
 \fm^{hNQ}\subseteq\fm^{(N-1)Q+h(Q-1)+1}
 \subseteq(\fm^N)^{[Q]}\subseteq H^{[Q]}.
\]
By the Hilbert--Samuel estimate for the fixed module $C$,
\[
 \ell(C/H^{[Q]}C)\le\ell(C/\fm^{hNQ}C)\le A_R(NQ)^{d-1}.
\]
It follows that
\[
 \frac{a_{j+1}}{p^{(j+1)d}}-\frac{a_j}{p^{jd}}
 \le \frac{A_R N^{d-1}}{p^d}\,p^{-j}.
\]
Summing and using $H^{[Q]}\subseteq H^Q$ gives
\[
 \frac{\ell(R/H^Q)}{Q^d}\le\frac{a_j}{Q^d}
 \le\ell(R/H)+\frac{A_R N^{d-1}}{p^d(1-p^{-1})}.
\]
The left side tends to $e(H)/d!$.
\end{proof}

The bound $\fm^{hNQ}\subseteq H^{[Q]}$ uses $\fm^N\subseteq H$.
For comparison, \cite[Theorem~A]{TT-LC} gives a normal hypersurface
in characteristic two and a height-two prime $P$ for which the
Loewy length of $H^0_{\fm}(R/P^{[Q]})$ is not $O(Q)$.

\subsection{Passage to the limit}\label{subsec:passage}

For related work on Frobenius volumes under finite morphisms
\'etale in codimension one, see J.~Liu \cite{JL}.

\begin{proof}[Proof of Proposition~\ref{prop:invariant}]
Fix an $\fm$-primary ideal $I$ and put $t=t(I)>0$. On $T_q$ set
$U^0=T_q$, $U^a=0$ for $a>P$ and
\[
 U^a=\operatorname{im}\bigl(w I^{\lceil ta\rceil}\longrightarrow T_q\bigr)
        \qquad(0<a\le P).
\]
If $\sum_i a_i>q-1$, then $m=\sum_i\lceil ta_i\rceil>(q-1)t$,
so $I^m\subseteq K_q^+$ by \eqref{eq:threshold}. At least one $a_i$
is positive. Thus $\prod_i U^{a_i}$ lies in the image of
$wI^m\subseteq K_q^-$ by \eqref{eq:splitpower}, proving feasibility.

For $0<a\le P$, multiplication by $w$ induces a map
$R/I^{\lceil ta\rceil}\to T_q/U^a$ with cokernel $R/(w,K_q^-)$. Thus
\[
 \operatorname{codim}_{T_q} U^a
 \le \ell(R/I^{\lceil ta\rceil})+\ell(R/(w,\fm^{hq})).
\]
The second term is $O_{R,w}(q^{d-1})$ and contributes only
$O_{R,w}(q^{d-1}/P^d)=o(1)$ to \eqref{eq:Aq}. For the first,
the Hilbert--Samuel formula gives
\[
 \ell(R/I^{\lceil ta\rceil})=\frac{e(I)}{d!}(ta)^d+O_I(1+a^{d-1}).
\]
Consequently
\begin{equation}\label{eq:integralHS}
 \lim_{P\to\infty}\frac{(d+2)!}{P^{d+2}}\int_0^P
 (P-a)\ell(R/I^{\lceil ta\rceil})\,da=e(I)t^d,
\end{equation}
since $\int_0^1(1-s)s^d\,ds=1/((d+1)(d+2))$. Thus
$\limsup_q A_q\le e(I)t^d$ for each fixed $I$. Taking the infimum
gives $\limsup_q A_q\le V(R,B)$.

Conversely, let $U$ minimize \eqref{eq:Aq} and let $H_a$ be the
inverse image of $U^a$ in $R$ for $0<a\le P$. By Lemma~\ref{lem:unique}
it is an ideal containing $K_q^-$, proper since $U^a$ contains no
unit. Its extension to $\widehat R$ is the inverse image of $U^a$
under $\widehat R\to T_q$, hence stable under $\mathcal G$ by
Lemmas~\ref{lem:base} and~\ref{lem:unique}. Since
$a\lceil q/a\rceil>q-1$, feasibility gives $(U^a)^{\lceil q/a\rceil}=0$.
Together with $R/H_a\simeq T_q/U^a$ this yields
\[
 H_a^{\lceil q/a\rceil}\subseteq K_q^-,\qquad
 \ell(R/H_a)=\operatorname{codim}_{T_q}U^a.
\]
By \eqref{eq:upperrq},
\[
 t(H_a)\le\frac{\lceil q/a\rceil+d-1}{q}
 \le\frac{1+dP/q}{a}.
\]
Let $V_*$ be the infimum of $e(H_a)t(H_a)^d$ over all these ideals
as $q$ and $0<a\le P$ vary. Since $\fm^{hq}\subseteq H_a$,
Lemma~\ref{lem:lech} gives
\[
 \frac{V_*a^d}{(1+dP/q)^d}
 \le e(H_a)\le d!\operatorname{codim}_{T_q}U^a+C_R(hq)^{d-1}.
\]
Integrating against $P-a$ on $[0,P]$ and using \eqref{eq:Aq} gives
\[
 \frac{V_*}{(1+dP/q)^d}
 \le A_q+\frac{(d+1)(d+2)}2\, C_R\,\frac{(hq)^{d-1}}{P^d}.
\]
Since $P/q\to0$ and $q^{d-1}/P^d\to0$, we obtain
\[
 V_*\le\liminf_q A_q\le\limsup_q A_q\le V(R,B)\le V_* .
\]
All the $H_a$ are invariant, so this also proves \eqref{eq:limitA}.
\end{proof}

\subsection{Comparison with the \texorpdfstring{$F$}{F}-signature}\label{subsec:sig}

For zero boundary the comparison is due to Y.~Liu
\cite[Theorem~6.18]{r24}. See also Xu and Zhuang \cite[item~47]{r38}.
In characteristic two, even a strongly $F$-regular hypersurface can
have transcendental $F$-signature \cite[Theorems~E and~F]{T-Monsky}.

\begin{proposition}\label{prop:real}
Let $(R,B)$ be strongly $F$-regular with real boundary. For the levels
of Lemma~\ref{lem:rq},
\[
 \lim_q\frac{\ell(R/K_q^-)}{q^d}
 =\lim_q\frac{\ell(R/K_q^+)}{q^d}=\sig(R,B).
\]
In particular,
\[
 d!\,\sig(R,B)\le V(R,B)\le d!\,d^d\,\sig(R,B).
\]
\end{proposition}

\begin{proof}
For the Cartier algebra defined by $E_q^+$, the splitting number
at level $q$ is $\ell(R/K_q^+)$ since the residue field is perfect.
As $1$ splits at every level of the chosen sequence, the limit for
$K_q^+$ follows from
\cite[\S4.3.1, Proposition~3.5 and Theorem~3.11]{r5}.

By \eqref{eq:splitpower}, multiplication by $w$ induces a map
$R/K_q^+\to R/K_q^-$. Its cokernel and the inclusion
$K_q^-\subseteq K_q^+$ give
\[
 \begin{aligned}
 0\le\ell(R/K_q^-)-\ell(R/K_q^+)
    &\le\ell\bigl(R/(w,K_q^-)\bigr)\\
    &\le\ell\bigl(R/(w,\fm^{hq})\bigr)=O_{R,w}(q^{d-1}).
 \end{aligned}
\]
Thus the two limits agree. Compare the proof of \cite[Lemma~4.17]{r5}.

For every $\fm$-primary ideal $I$ we have $I^{r_q(I)+1}\subseteq K_q^+$.
By \eqref{eq:rq} and the Hilbert--Samuel formula,
\[
 \sig(R,B)\le\lim_q\frac{\ell(R/I^{r_q(I)+1})}{q^d}
 =\frac{e(I)t(I)^d}{d!}.
\]
Taking the infimum gives the lower bound. For the upper bound,
\eqref{eq:upperrq} with $I=K_q^-$ and $a=1$ gives $t(K_q^-)\le d/q$.
Since $\fm^{hq}\subseteq K_q^-$, Lemma~\ref{lem:lech} gives
\[
 V(R,B)\le e(K_q^-)t(K_q^-)^d
 \le\left(\frac dq\right)^d
 \bigl(d!\,\ell(R/K_q^-)+O_R(q^{d-1})\bigr).
\]
Let $q$ tend to infinity.
\end{proof}

\begin{proof}[Proof of Corollary~\ref{cor:B}]
Apply Proposition~\ref{prop:real} on each geometric closed fibre and
then Theorem~\ref{thm:A}. The constants depend only on $d$, so $w$
may vary with the fibre.
\end{proof}

Restriction of maps gives $\sig(R_s)\ge\sig(R_s,B_s)$. Thus the lower
bound applies to the underlying ring even when $K_X$ is not
$\Q$-Cartier. For comparison, suppose $x$ is the vertex of a standard
graded normal domain over $\C$ and $\Delta$ is rational. Luo and
Polstra \cite[Main Theorem~3]{r26} give a lower bound of the form
$C(d,c)V_0^d$ for the characteristic-zero $F$-signature of the
underlying ring, where $c$ is the embedding codimension.

Truong and Yen \cite[Theorem~1.3]{TY-gHK} prove convergence in
$[0,\infty]$ of normalized generalized Hilbert--Kunz functions
for all finite modules over an $F$-finite local domain of positive
$F$-signature.

\subsection{Descent to the residue field}\label{subsec:descent}

Let $R$ be the local ring at a rational point of a geometrically
normal and geometrically integral variety of positive dimension over
a finite field $k$. Let $B$ be an effective real divisor on $\Spec R$
and $\bar B$ its pullback to $\bar R=R\otimes_k\bar k$. As a union
of local extensions over finite fields, $\bar R$ is local with
maximal ideal $\fm\bar R$. Use the definitions of
Section~\ref{subsec:splittings} over both fields.

\begin{corollary}\label{cor:descent}
The pair $(R,B)$ is strongly $F$-regular if and only if
$(\bar R,\bar B)$ is. In this case
\[
 \Fvol(R,B)=\Fvol(\bar R,\bar B),\qquad
 \sig(R,B)=\sig(\bar R,\bar B).
\]
Moreover, $\fpt_{R,B}(I)=\fpt_{\bar R,\bar B}(I\bar R)$ for every
nonzero proper ideal $I$ of $R$.
\end{corollary}

\begin{proof}
For each $q$, the base change in Section~\ref{subsec:fixed} applies
to both roundings. The Frobenius modules are finitely presented,
so we may pass to the union of the finite extensions. Flat base
change of the evaluation kernel in Lemma~\ref{lem:base} gives
\[
 K_q^\pm(\bar R,\bar B)=K_q^\pm(R,B)\bar R .
\]
Thus an element of $R$ splits over $\bar R$ exactly when it splits
over $R$. This proves descent of strong $F$-regularity. Ascent follows
from the norm argument in Section~\ref{subsec:fixed}.

Assume strong $F$-regularity. The containment $I^a\subseteq K_q^+$
holds exactly when it holds after extension, so the thresholds agree
by \eqref{eq:threshold}, whose proof works over $k$. Extension preserves
length since $k$ extends to $\bar k$. The quotients by $K_q^+$ thus
give the same signatures by the splitting number formula in the proof
of Proposition~\ref{prop:real}. The quotients by powers of $\fm$-primary
ideals give the same multiplicities. Hence $V(\bar R,\bar B)\le V(R,B)$.

For the reverse inequality, take $q=p^{j!}$ with $j$ large.
The Galois group of $\bar k/k$ acts semilinearly on
$\bar T_q=T_q\otimes_k\bar k$. It preserves products and dimensions,
hence both feasibility in \eqref{eq:feasible} and the quantity
minimized in \eqref{eq:Aq}. By Lemma~\ref{lem:unique} every step of
the minimizing filtration of $\bar T_q$ is Galois stable. In a
$k$-basis of $T_q$ the reduced row echelon matrix of each step is
unique, so its entries lie in $k$. The step is therefore the extension
of an ideal of $T_q$, obtained by intersecting it with $T_q$.
By flatness its inverse image in $\bar R$ is the extension of the
corresponding inverse image in $R$.

By Proposition~\ref{prop:invariant} these inverse images suffice to
compute $V(\bar R,\bar B)$. Each has the same multiplicity and
threshold as its contraction, so $V(R,B)\le V(\bar R,\bar B)$.
\end{proof}

\section{Uniform approximation}\label{sec:multiplier}

Fix a strongly $F$-regular pair $(R,B)$ as in Section~\ref{subsec:splittings}. We approximate
$V$ by contracting invariant ideals under Frobenius and adding $\fm^D$.

\subsection{Contraction under Frobenius}
For $Q=p^e$ and an $\fm$-primary ideal $H$, its contraction
$J_Q(H)=\{g\in R:g^Q\in H\}$ has radical $\fm$ and is the largest
ideal $J$ with $J^{[Q]}\subseteq H$.

\begin{proposition}\label{prop:multiplier}
There exists $0\ne c\in R$ such that for every invariant $\fm$-primary
ideal $H$ and every power $Q$ of $p$,
\begin{equation}\label{eq:multiplier}
 c^QH\subseteq J_Q(H)^{[Q]}\subseteq H.
\end{equation}
\end{proposition}

Before proving~\eqref{eq:multiplier} in Section~\ref{subsec:coordinates},
we derive the approximation.

\begin{proposition}\label{prop:bound}
Let $c$ be as in Proposition~\ref{prop:multiplier} and put
$h(c)=e_{\fm}(R/(c))$, with $h(c)=0$ for a unit.
For every $L>0$ and integer $D\ge 1$,
\[
 V_D\le \left(1+\frac{dL}{D}\right)^d
        \left(V+d\,h(c)\frac{D^{d-1}}{L^d}\right).
\]
The same bound holds for the infimum over invariant ideals.
\end{proposition}

\begin{proof}
Fix an invariant $\fm$-primary ideal $I$ with $t=t(I)$.
For each power $Q$ of $p$ put
\[
 n=\lceil LQt\rceil,\qquad J=J_Q(I^n),\qquad
 \mathfrak b=J+\fm^D.
\]
To check invariance, note that for any $\fm$-primary ideal $H$,
\[
 J_Q(H)\widehat R=\{f\in\widehat R:f^Q\in H\widehat R\}.
\]
Taking $Q$th powers gives the inclusion from left to right.
Conversely, if $f^Q\in H\widehat R$, choose $g\in R$ representing
$f$ in $\widehat R/H\widehat R=R/H$. Then $g^Q\in H$ and
$f-g\in H\widehat R\subseteq J_Q(H)\widehat R$.
Contraction preserves invariance since automorphisms commute with Frobenius.

Proposition~\ref{prop:multiplier} gives
\[
 c^QI^n\subseteq J^{[Q]}\subseteq I^n.
\]
The right inclusion and Lemma~\ref{lem:rq} give
\begin{equation}\label{eq:contract-t}
 \begin{aligned}
 t(\mathfrak b)&\le t(J)+\frac{d}{D}
                 =Q\,t(J^{[Q]})+\frac{d}{D}\\
               &\le \frac{Qt}{n}+\frac{d}{D}
                 \le \frac{1}{L}+\frac{d}{D}.
 \end{aligned}
\end{equation}
Raising the left inclusion to the $m$th power gives
$c^{Qm}I^{nm}\subseteq(J^{[Q]})^m\subseteq\mathfrak b^{Qm}$,
so multiplication by $c^{Qm}$ defines a map
\[
 R/I^{nm}\longrightarrow R/\mathfrak b^{Qm}.
\]
Since $\fm^{DQm}\subseteq\mathfrak b^{Qm}$, the cokernel
$R/(\mathfrak b^{Qm},c^{Qm})$ is a quotient of $R/(c^{Qm},\fm^{DQm})$.
Filtering the latter ring by powers of $c$ gives $Qm$ successive
quotients, each an image of $R/(c,\fm^{DQm})$. Hence
\[
 \ell(R/\mathfrak b^{Qm})\le \ell(R/I^{nm})+Qm\,\ell(R/(c,\fm^{DQm})).
\]
Fix $Q$, divide by $(Qm)^d/d!$ and let $m\to\infty$.
For a nonunit $c$, the last term contributes $d\,h(c)D^{d-1}$ by the
Hilbert--Samuel formula in dimension $d-1$. For a unit it vanishes.
Thus
\begin{equation}\label{eq:contract-e}
 e(\mathfrak b)\le \left(\frac{n}{Q}\right)^d e(I)+d\,h(c)D^{d-1}.
\end{equation}
This includes $d=1$, when $\ell(R/(c,\fm^{DQm}))$ is eventually constant.

Let $V_D^{\mathrm{inv}}$ denote the restricted infimum.
Since $V_D\le V_D^{\mathrm{inv}}\le e(\mathfrak b)t(\mathfrak b)^d$,
we combine~\eqref{eq:contract-t} and~\eqref{eq:contract-e} and let
$Q\to\infty$ with $I,L,D$ fixed. As $n/Q\to Lt$, we obtain
\[
 V_D^{\mathrm{inv}}\le \left(1+\frac{dL}{D}\right)^d
 \left(e(I)t^d+d\,h(c)\frac{D^{d-1}}{L^d}\right).
\]
Take the infimum over invariant $I$ and apply Proposition~\ref{prop:invariant}.
\end{proof}

\subsection{Changes of formal coordinates}\label{subsec:coordinates}
In one variable, write $g(y)=\sum_{i<Q}h_i(y)^Q y^i$ with $h_i\in k[y]$.
Modulo $T^Q$ we have
\[
 g(y+T)\equiv\sum_{i<Q}h_i(y)^Q(y+T)^i.
\]
The right side has degree less than $Q$ in $T$, so the first $Q$
coefficients on the left determine it. Substituting $T=X-y$ recovers
the $h_i(y)^Q$.

To do this in the fraction field of $R$, we turn translations into
automorphisms of $\widehat R$ using the scaled Taylor expansions of
Ajit and Apsley \cite[Proposition~2.6 and Corollaries~2.7, 2.9]{r1}
and the implicit function argument of Luo and Polstra
\cite[Lemma~3.1 and Corollary~3.2]{r26}. For splitting ideals and
differential operators see also \cite[Proposition~5.10]{r2}.

For rational boundaries, Ajit and Apsley show that the splitting ideal
at level $Q$ is stable under scaled operators of total order less~than~$Q$.

Here we need the same multiplier for every invariant ideal.
Formal automorphisms give the Taylor coefficients in all orders,
including every multi-index with $0\le\alpha_i<Q$ for each $i$.

Write $R=(B_0)_{\mathfrak p}$ for an affine $k$-domain $B_0$ and
put $E=\operatorname{Frac} B_0$. Choose $d+r$ generators of $B_0$ over $k$.

Since $k$ is perfect, $\dim_E\Omega_{E/k}=d$, so the conormal
sequence gives rank $r$ for the Jacobian matrix of the relations.
Label the generators $y_1,\ldots,y_d,z_1,\ldots,z_r$ and choose
polynomial relations $f_1,\ldots,f_r$ so that
\[
 M=(\partial f_i/\partial z_j)_{i,j},\qquad
 \delta=\det M\ne 0\quad\text{in }B_0.
\]
If $r=0$, put $\delta=1$.

The relations express the $dz_j$ in terms of the $dy_i$, so the
$dy_i$ form a basis of $\Omega_{E/k}$.
For $K=k(y_1,\ldots,y_d)$ the map
$E\otimes_K\Omega_{K/k}\to\Omega_{E/k}$ is surjective.
Since $\dim_K\Omega_{K/k}=\operatorname{trdeg}_k K\le d$, the $y_i$
are algebraically independent. Also $\Omega_{E/K}=0$, so $E/K$ is
finite separable.

Let $T=(T_1,\ldots,T_d)$. The map $K\to E[[T]]$ sending $y$ to $y+T$
extends uniquely to a map
\[
 \tau\colon E\longrightarrow E[[T]],\qquad
 \tau(g)=\sum_\alpha D_\alpha(g)T^\alpha
\]
which reduces to the identity at $T=0$. Indeed, formal \'etaleness gives
successive lifts modulo the powers of $(T)$ \cite[Tag~00UP]{r32}.
The $D_\alpha$ are the Hasse--Schmidt coefficients \cite{r36,r1}.

Choose $0\ne u\in\mathfrak p$ vanishing on each component of $B$
and put $\lambda=u^2\delta^2$. Substitute $\lambda T$ for $T$ in
$\tau(g)$, keeping $\lambda$ fixed in the target. Here $\delta^2$
clears denominators, while $u^2$ ensures convergence after specialization
and makes the maps act trivially on the boundary.

\begin{lemma}\label{lem:taylor}
For $g\in B_0$ and $|\alpha|>0$ we have
\begin{equation}\label{eq:taylor}
 \lambda^{|\alpha|}D_\alpha(g)\in u^{2|\alpha|}\delta B_0.
\end{equation}
If $H$ is invariant and $g\in H\cap B_0$, then every coefficient of
$\tau(g)(\lambda T)$ belongs to $H$.
\end{lemma}

\begin{proof}
By the product rule we need only check~\eqref{eq:taylor} on the
generators. It holds for the $y_i$. Write $\tau(z)(\lambda T)=z+Z$
and denote the part of $Z$ of degree $j$ in $T$ by $Z_j$.
The linear terms of $f_i(y+\lambda T,z+Z)=0$ give
\[
 MZ_1=-\lambda(\partial f_i/\partial y_\ell)_{i,\ell}T.
\]
Multiplying by the adjugate of $M$ and using $\lambda=u^2\delta^2$
gives $Z_1\in u^2\delta B_0[T]^r$.

For $j>1$ the terms involving $Z_j$ give $MZ_j$. Each remaining term
of degree $j$ has a coefficient in $B_0$ and at least two factors of
positive degree, so by induction it lies in $u^{2j}\delta^2B_0[T]$.
Multiplying by the adjugate and dividing by $\delta$ gives
$Z_j\in u^{2j}\delta B_0[T]^r$.
Since $\tau$ is defined on $E$, all relations of $B_0$ hold.
We use the chosen equations only to estimate coefficients.

For $g\in B_0$ the terms of degree $j>0$ in $\tau(g)(\lambda T)$
have coefficients in $\fm^{2j}$. Evaluation at $a\in k^d$ defines
a homomorphism $B_0\to\widehat R$ congruent to the identity modulo
$\fm\widehat R$. It sends $B_0\setminus\mathfrak p$ to units, hence
extends by localization and completion to a continuous endomorphism
$\sigma_a$ of $\widehat R$. By \eqref{eq:taylor},
$\sigma_a(g)-g\in u^2\widehat R$ for $g\in B_0$, hence for all
$g\in\widehat R$ by localization and completeness. As $u^2\in\fm^2$,
$\sigma_a$ fixes $k$ and $\fm/\fm^2$, hence the associated graded
ring. By induction it is an isomorphism modulo each power of $\fm$,
so it is an automorphism by passage to the inverse limit.
For each boundary prime $\mathfrak p_i$ we have $u\in\mathfrak p_i$.
Thus $\sigma_a$ is the identity modulo $\mathfrak p_i\widehat R$,
giving $\sigma_a^{-1}(\mathfrak p_i\widehat R)=\mathfrak p_i\widehat R$.
This proves $\sigma_a\in\mathcal G$.

For $g\in H\cap B_0$, invariance gives $\sigma_a(g)\in H\widehat R$
for every $a$. Modulo $H\widehat R$ the series is a polynomial,
since $H$ contains a power of $\fm$.
This polynomial with coefficients in the finite-dimensional $k$-space
$R/H$ vanishes on $k^d$. As $k$ is infinite, its coefficients
vanish, so the original coefficients lie in $H\widehat R\cap R=H$.
\end{proof}

\begin{proof}[Proof of Proposition~\ref{prop:multiplier}]
Take $c=\lambda^d$ and fix $Q$.
The extensions $E^Q/K^Q$ and $K/K^Q$ are respectively separable and
purely inseparable, hence linearly disjoint.
Since $[E^Q:K^Q]=[E:K]$, we have $E=E^QK$.
Thus the monomials $y^\alpha$ with $0\le\alpha_i<Q$ form a basis of
$E$ over $E^Q$, as they do of $K$ over $K^Q$.

Since $H\cap B_0$ generates $H$ after localization, take $g\in H\cap B_0$
and write
\[
 g=P(y),\qquad P(X)=\sum_{0\le\alpha_i<Q} h_\alpha^Q X^\alpha
 \quad(h_\alpha\in E).
\]
Although $h_\alpha$ need not lie in $R$, we claim that
$\lambda^d h_\alpha\in J_Q(H)$.

Write $P(y+T)=\sum_\beta a_\beta T^\beta$.
Since every nonconstant term of $\tau(h_\alpha)^Q$ is divisible by
some $T_i^Q$, we have in $E[[T]]$
\[
 \tau(g)(\lambda T)\equiv P(y+\lambda T)
 \pmod{(T_1^Q,\ldots,T_d^Q)}.
\]
The right side has degree less than $Q$ in each variable, so all its
coefficients occur on the left. Lemma~\ref{lem:taylor} gives
\[
 \lambda^{|\beta|} a_\beta\in H\qquad(0\le\beta_i<Q).
\]
Substitute $T=X-y$ in $P(y+T)$. Since $|\beta|\le d(Q-1)$,
\[
 \lambda^{dQ}P(X)=\sum_\beta
 \lambda^{dQ-|\beta|}\bigl(\lambda^{|\beta|}a_\beta\bigr)
 (X-y)^\beta\in HR[X].
\]
The coefficient $(\lambda^d h_\alpha)^Q$ of $X^\alpha$ belongs to $H$.
Thus $\lambda^d h_\alpha$ is integral over $R$, hence lies in $R$
by normality and in $J_Q(H)$ by definition.
Evaluating at $X=y$ gives
\[
 c^Qg=\sum_\alpha(\lambda^d h_\alpha)^Q y^\alpha\in J_Q(H)^{[Q]}.
\]
The other inclusion in~\eqref{eq:multiplier} is immediate.
\end{proof}

\begin{remark}
The invariance hypothesis is essential for a common multiplier.
In $R=k[x,y]_{(x,y)}$ fix $c\ne 0$ and choose linear coordinates so
that $c(0,y)\ne 0$. Put $v=\ord_y c(0,y)$ and take
$H=(x,y^{Q(v+1)})$ for $Q>1$. Then
\[
 J_Q(H)=(x,y^{v+1}),\qquad
 c^Qx\notin(x^Q,y^{Q(v+1)})=J_Q(H)^{[Q]}.
\]
Indeed, modulo $x^Q$ the product is $xc(0,y)^Q$.
\end{remark}

\subsection{The estimate in families}\label{subsec:mult-family}
The constant $C_R$ in Lemma~\ref{lem:lech} drops out in
the limit~\eqref{eq:limitA}. In Proposition~\ref{prop:bound}
only $h(c)$ needs a uniform bound.

\begin{proof}[Proof of Theorem~\ref{thm:approx}]
Shrink $S$ so that the geometric closed fibres are strongly $F$-regular
at the section. For rational $\Delta$ this follows from
Section~\ref{subsec:fixed}. For real $\Delta$ restrict the splittings
for the reductions of a rational klt boundary $\Delta'\ge\Delta$. We use only the
construction of $\Delta'$ in the proof of Lemma~\ref{lem:real}.

Present the coordinate ring $\mathcal A$ of our affine model as a
quotient of a polynomial ring in $d+r$ variables over $A$. On the
generic fibre choose a nonzero Jacobian minor $\delta$ of size $r$
as in Section~\ref{subsec:coordinates}. The section and the support
of the boundary form a proper closed subset of this affine fibre,
so some nonzero function $u$ vanishes on both.

Clear denominators so that the relations are defined over $A$ and
$u\in\mathcal A$ vanishes along the section and the boundary.
The image of $u\delta\ne0$ is constructible and contains the generic
point of $S$, so after shrinking this open meets every geometric fibre.
The minor $\delta_s$ may vanish at the section, but it is nonzero
in the function field of the fibre. As in Section~\ref{subsec:coordinates},
the remaining $d$ coordinates give a basis of differentials there.
Thus Proposition~\ref{prop:multiplier} holds on every geometric closed
fibre with $c_s=(u_s^2\delta_s^2)^d$.

In the local ring of the generic fibre at the section, complete the nonzero nonunit
$c=(u^2\delta^2)^d$ to a system of parameters $c,w_2,\ldots,w_d$.
The ideal they generate contains a power of the maximal ideal.

This containment and the vanishing of the parameters along the section
spread after clearing finitely many denominators invertible at the
generic section. Thus, after shrinking $S$, for a fixed $N$ we have
\[
 \fm_s^N\subseteq\mathfrak q_s=(c_s,w_{2,s},\ldots,w_{d,s})
 \subseteq\fm_s.
\]
Monomials of degree less than $N$ in fixed generators of the section
ideal give a common bound $E_0$ for $\ell(R_s/\mathfrak q_s)$.
Since $R_s$ is Cohen--Macaulay and $c_s$ is a nonzerodivisor, the
parameter ideals $\mathfrak q_s$ in $R_s$ and
$\mathfrak q_s/(c_s)$ in $R_s/(c_s)$ both have multiplicity
$\ell(R_s/\mathfrak q_s)$. Monotonicity of multiplicity therefore gives
\[
 e(\fm_s)\le E_0,\qquad h(c_s)\le E_0.
\]
For $d=1$ the second assertion simply bounds the length of $R_s/(c_s)$.

Proposition~\ref{prop:bound} gives~\eqref{eq:trunc} with $C=dE_0$.
Also $V\le e(\fm_s)t(\fm_s)^d\le d^d E_0$ by Lemma~\ref{lem:rq}.
For $L=D^{d/(d+1)}$ the two terms $L/D$ and $D^{d-1}/L^d$ both
equal $D^{-1/(d+1)}$. Substitution in~\eqref{eq:trunc} gives the
asserted uniform bound on $V_D-V$.
\end{proof}

\subsection{Isolated singularities}

For an isolated singularity with zero boundary we can vary the
multiplier in Proposition~\ref{prop:multiplier} and bound the
multiplicity without passing to a hypersurface.

\begin{proposition}\label{prop:isolated}
In Theorem~\ref{thm:approx} assume that $\Delta=0$ and that a punctured
neighbourhood of $x$ is smooth. After shrinking the base there is an
integer $h\ge1$ such that on every geometric closed fibre, for all
integers $D\ge1$,
\begin{equation}\label{eq:root-bound}
 0\le V_D^{1/d}-V^{1/d}\le \frac{h^2}{D}e(\fm)^{1/d}.
\end{equation}
In particular $0\le V_D-V\le d^d h^2e(\fm)/D$.
\end{proposition}

\begin{proof}
Fix a presentation as in Section~\ref{subsec:mult-family}.
On the generic fibre let $\delta$ run over the nonzero minors of size $r$
of the Jacobian matrix of a finite set of defining equations, taking
$\delta=1$ if $r=0$. Let $u$ run over the nonzero members of a finite
generating set of the section ideal. Let $\mathfrak c$ be the ideal
generated by all the products $(u\delta)^{2d}$.
On the punctured spectrum the $u$ generate the unit ideal, as do the
minors by smoothness and the Jacobian criterion.
Hence $\fm^h\subseteq\mathfrak c$ for some $h\ge1$.
By faithful flatness we may check this containment in the complex
local ring.

Spread out the finitely many equations expressing this containment,
keeping each $u\delta$ nonzero on every fibre as in
Section~\ref{subsec:mult-family}. The proof of
Proposition~\ref{prop:multiplier} applies to each $c=(u\delta)^{2d}$.
Thus on every geometric closed fibre, for any invariant $\fm$-primary
ideal $H$ and any power $q$ of $p$,
\begin{equation}\label{eq:many-multipliers}
 (\fm^h)^{[q]}H\subseteq\mathfrak c^{[q]}H
 \subseteq J_q(H)^{[q]}\subseteq H .
\end{equation}

Fix a fibre, an invariant $\fm$-primary ideal $I$ and $D\ge1$.
Put $t=t(I)>0$ and $j=r_q(I)$. For large $q$ we have
$j\ge1$ by~\eqref{eq:rq}. Choose $g\in I^j$ and $\phi\in\mathcal C_q$
with $\phi(g)=1$. For each generator $c$ of $\mathfrak c$,
\eqref{eq:many-multipliers} gives $c^q g\in J_q(I^j)^{[q]}$.
Since $\phi(a^qz)=a\phi(z)$, we get
$c=\phi(c^qg)\in J_q(I^j)$, whence $c^q\in I^j$. Thus
\[
 (\fm^h)^{[q]}\subseteq\mathfrak c^{[q]}\subseteq I^j .
\]

Take $q$ large enough that $N=\lfloor Dj/h\rfloor\ge1$ and put
\[
 H=I^N+(\fm^D)^{[q]},\qquad J=J_q(H).
\]
Both ideals are invariant, and $\fm^D\subseteq J\subseteq\fm$.
Now
\[
 \bigl((\fm^D)^{[q]}\bigr)^h
 =\bigl((\fm^h)^{[q]}\bigr)^D\subseteq I^{jD}\subseteq (I^N)^h .
\]
Every $z\in(\fm^D)^{[q]}$ satisfies $z^h\in (I^N)^h$, so $H$ is
integral over $I^N$. By
Lemma~\ref{lem:rq} and invariance of multiplicity under reductions,
\[
 e(H)=N^d e(I),\qquad t(J)=q\,t(J^{[q]})\le q\,t(H)=\frac{qt}{N}.
\]
By \eqref{eq:many-multipliers}, monotonicity and Minkowski's inequality
\cite[Corollary~17.7.3(3)]{r15},
\[
 q e(J)^{1/d}\le e\bigl((\fm^h)^{[q]}H\bigr)^{1/d}
 \le hq e(\fm)^{1/d}+N e(I)^{1/d}.
\]
Here $L^{[q]}$ is a reduction of $L^q$ for any $\fm$-primary $L$,
as in Lemma~\ref{lem:rq}. It follows that
\[
 V_D^{1/d}\le e(J)^{1/d}t(J)
 \le e(I)^{1/d}t+\frac{hqt}{N}e(\fm)^{1/d}.
\]
As $q\to\infty$, $j/q\to t$ and $N/q\to Dt/h$.
Taking the infimum over invariant $I$ now gives~\eqref{eq:root-bound}
by Proposition~\ref{prop:invariant}. The same argument applies to
$V_D^{\mathrm{inv}}$.

Finally $V^{1/d}\le V_D^{1/d}\le d\,e(\fm)^{1/d}$. Factoring the
difference of $d$th powers gives the stated estimate. Only $h$ and
the bound for $e(\fm)$ in Section~\ref{subsec:mult-family} have to
be uniform in the fibre. The choice of $q$ may depend on $I$ and $D$.
\end{proof}

\begin{remark}
Theorem~\ref{thm:approx} also holds over the finite residue fields.
In both proofs we may start over $\bar k$ with the Galois stable
invariant ideals of Corollary~\ref{cor:descent}. They suffice for
the infimum. Powers, Frobenius powers, sums and $J_Q$ preserve
Galois stability. Hence $J_Q(I^n)+\fm^D$ in Proposition~\ref{prop:bound}
and $J_q(H)$ in Proposition~\ref{prop:isolated} descend by row reduction
modulo $\fm^D$, with unchanged multiplicities and thresholds.
\end{remark}

\section{The Frobenius alpha invariant}\label{sec:alpha}

\subsection{The threshold of an element}
Let $(R,B)$ be a strongly $F$-regular local pair as in
Section~\ref{subsec:splittings}, with $d\ge2$ and $G=\gr_{\fm}R$
a domain. Write $u=t(\fm)$. For $0\ne f\in\fm$ put
$t(f)=t((f))$ and $\ord_{\fm}(f)=\max\{j:f\in\fm^j\}$.

\begin{proposition}\label{prop:alpha}
If $b=\ord_{\fm}(f)$, then for every real $\lambda\ge0$,
\begin{equation}\label{eq:alpha}
 (1+\lambda)V(R,B)\le e(\fm)\bigl(u+\lambda b\,t(f)\bigr)^d.
\end{equation}
\end{proposition}

\begin{proof}
For positive integers $a,D$ with $D\ge ab$, put $J=(f^a)+\fm^D$.
We claim that
\begin{equation}\label{eq:element}
 e(J)\le abD^{d-1}e(\fm),\qquad
 D\,t(J)\le u+\left(\frac{D}{a}-b\right)t(f).
\end{equation}

Since $G$ is a domain, the initial form of $f^a$ is a nonzerodivisor
of degree $ab$ and generates the initial ideal of $(f^a)$. Thus the
Hilbert series of $\gr_{\fm}(R/(f^a))$ is that of $G$ multiplied by
$1-z^{ab}$, so $e_{\fm}(R/(f^a))=ab\,e(\fm)$. Choose $d-1$ elements
of $\fm^D$ whose images generate a reduction of $\fm^D$ modulo $f^a$.
Together with $f^a$ they generate a parameter ideal
$\mathfrak q\subseteq J$. Since $R$ is Cohen--Macaulay,
\[
 e(J)\le e(\mathfrak q)=\ell(R/\mathfrak q)
 =D^{d-1}e_{\fm}(R/(f^a))=abD^{d-1}e(\fm).
\]

Now suppose $z\in J^N$ splits at level $q$. Write
\[
 z=\sum_{i=0}^N z_i,\qquad z_i\in f^{ai}\fm^{D(N-i)}.
\]
Since $R$ is local, a map sending $z$ to $1$ sends some $z_i$ to a
unit. This $z_i$ splits at $q$ and lies in both $(f)^{ai}$ and
$\fm^{abi+D(N-i)}$. By \eqref{eq:threshold},
\[
 ai\le(q-1)t(f),\qquad abi+D(N-i)\le(q-1)u .
\]
Since $D/a-b\ge0$,
\[
 \begin{aligned}
 DN&\le(q-1)u+\left(\frac{D}{a}-b\right)ai\\
   &\le(q-1)\left(u+\left(\frac{D}{a}-b\right)t(f)\right).
 \end{aligned}
\]
Taking the supremum of $N/(q-1)$ proves \eqref{eq:element}. Hence
\[
 V(R,B)\le e(J)t(J)^d
 \le\frac{ab}{D}\,e(\fm)\left(u+\left(\frac{D}{a}-b\right)t(f)\right)^d.
\]
Taking $D=\lceil ab(1+\lambda)\rceil$ and letting $a\to\infty$
proves \eqref{eq:alpha}.
\end{proof}

If $\fm$ computes $V(R,B)$, equality holds in \eqref{eq:alpha} at
$\lambda=0$, so comparing right derivatives gives $b\,t(f)\ge u/d$.
For the cones below equality may hold only in the limit. We therefore
let the characteristic tend to infinity first.

\subsection{Sections and thresholds}\label{subsec:sections}
Let $(Y,\Delta)$ be a globally $F$-regular projective pair of positive
dimension with rational boundary over an algebraically closed field of
characteristic $p>0$. For an ample Cartier divisor $L$ put
\[
 S(Y,L)=\bigoplus_{b\ge0}H^0(Y,\mathcal O_Y(bL)),\qquad
 C=\Spec S(Y,L).
\]
Let $B$ be the cone over $\Delta$ and $R$ the local ring at the vertex.
By the section ring criterion \cite[Proposition~5.3]{r31}, global
$F$-regularity of $(Y,\Delta)$ is equivalent to strong $F$-regularity
of $(C,B)$. It suffices to check this at the vertex. Indeed, the locus
where strong $F$-regularity fails is closed and $\mathbb G_m$-invariant,
so it contains the vertex if nonempty.

Following Pande \cite[Definitions~3.2, 3.4 and Remark~3.3 of the preprint]{r27}, write
\begin{equation}\label{eq:polaralpha}
 \alpha_F(Y,\Delta;L)=
 \inf_{\substack{b\ge1\\0\ne f\in S(Y,L)_b}} b\,\fpt_{R,B}((f)).
\end{equation}
To compare this with Pande's threshold of the divisor of $f$, note
that for every integer $a\ge0$,
\[
 R\bigl(\lceil(q-1)B+a\divi(f)\rceil\bigr)=f^{-a}R(E_q).
\]
Thus $f^a$ splits at $q$ for $B$ if and only if $1$ splits at $q$
for $B+\frac{a}{q-1}\divi(f)$. In \eqref{eq:threshold} a splitting
of any multiple of $f^a$ gives one of $f^a$ by precomposition with
multiplication. Conversely, if $1$ splits at $q$ for $B+c\divi(f)$
with $c\ge0$ real, iterate to level $Q=q^j$. Since
\[
 \lceil(Q-1)(B+c\divi(f))\rceil
 \ge\lceil(Q-1)B\rceil+\lfloor(Q-1)c\rfloor\divi(f),
\]
restriction gives a splitting of $f^{\lfloor(Q-1)c\rfloor}$ for $B$.
Letting $j\to\infty$ gives $t(f)\ge c$, proving the equivalence.

For a log Fano pair take $L=-r(K_Y+\Delta)$ with $r$ a positive
multiple of the index. Pande's normalizations
\cite[Definitions~5.2 and~5.3 of the preprint]{r27} give
\[
 \alpha_F(Y,\Delta)=r\,\alpha_F(Y,\Delta;L),\qquad
 \sig(Y,\Delta)=r\,\sig(R,B).
\]
Both invariants are independent of $r$. In particular, for $m\ge1$,
$\alpha_F(Y,\Delta;mL)=\alpha_F(Y,\Delta;L)/m$
\cite[Proposition~4.10 of the preprint]{r27}.

If $S(Y,L)$ is generated in degree one, then $\gr_{\fm}R=S(Y,L)$,
so every nonzero homogeneous element of degree $b$ has order $b$.
Taking the infimum in Proposition~\ref{prop:alpha} gives
\begin{equation}\label{eq:conealpha}
 (1+\lambda)V(R,B)\le e(\fm)\bigl(u+\lambda\alpha_F(Y,\Delta;L)\bigr)^d,
 \qquad d=\dim Y+1.
\end{equation}

\subsection{Reduction of the anticanonical cone}\label{subsec:anticanonical}

\begin{proof}[Proof of Theorem~\ref{thm:C}]
The complex cone pair $o\in(C,B)$ is klt
\cite[proof of Proposition~5.4]{r31}. Blowing up the vertex gives
the total space of $\mathcal O_Y(-L)$, with exceptional divisor $E$
the zero section. Its normal bundle is $\mathcal O_Y(-L)$, so
adjunction gives $K_Y+\Delta\sim_{\Q}-A_{C,B}(E)L$ and
$A_{C,B}(E)=1/r$.

Write $S_j=H^0(Y,jL)$ and let $\mathfrak n$ be the irrelevant ideal.
Since $\ord_E$ is the least homogeneous degree, summing the Hilbert
polynomial gives
\[
 \mathfrak a_m(\ord_E)=\left(\bigoplus_{j\ge m}S_j\right)_{\mathfrak n},
 \qquad \vol(\ord_E)=L^n=r^nW.
\]
Thus $0<\Theta\le1$ by \cite{r20} and \cite[Theorem~2.12]{r13}.
Equality on the right holds precisely when $\ord_E$ minimizes the
normalized volume, equivalently when $(Y,\Delta)$ is $K$-semistable
\cite[Theorem~4.2]{r24}.

Spread out the embedding by $L$, the boundary and the relation
$L\sim-r(K_Y+\Delta)$. If we adjoin coefficients, the lifting
argument of Section~\ref{subsec:fixed} preserves the geometric pairs
and residue characteristics on a dense open of the original base.

Take the ideal sheaf of the embedding flat over the base.
By semicontinuity a bound on its Castelnuovo--Mumford regularity on
the generic fibre holds on a dense open. Thus in all large degrees,
uniformly on this open, sections on the fibres lift to projective space
and their dimensions are constant by flatness. In the finitely many
remaining degrees use cohomology and base change after shrinking.
By generic flatness we may take the graded coordinate algebra flat
over the base, so each graded piece is finite locally free. The
surjection to the section ring is then an isomorphism in every degree
on each fibre, since it is so on the generic fibre.

The pullback of $\Delta$ to the punctured cone commutes with base
change and determines $B_s$ since the vertex has codimension $n+1\ge2$.

Write $V_s$ for the Frobenius volume at the vertex and $u_s$ for the
threshold of its maximal ideal. By Theorem~\ref{thm:A}, on a fixed
dense open set the cone pairs are strongly $F$-regular at the vertices
and $rV_s/W\to\Theta$. This proves \eqref{eq:ratio}. The section ring
criterion gives global $F$-regularity of the projective fibres.

Exclude primes dividing $r$. On the punctured cone
$r(K_{C_s}+B_s)$ is the pullback of $-L_s$ up to linear equivalence,
hence trivial by the tautological section. This extends across the
vertex by normality. Thus levels $q=p_s^e$ with $r\mid(q-1)$ are
admissible. Put $h=(q-1)/r$.
Write $S_j=H^0(Y_s,jL_s)$ for $j\in\Z$, so $S_0=k$. By Pande
\cite[Definition~2.8 and Remark~2.14 of the preprint]{r27}, the
quotient $T_q=R_s/K_q$ is graded with
$(T_q)_j=S_j/I_e^{\Delta_s}(jL_s)$ for $j\ge0$. The denominator
consists of sections killed by every map
$F_*^e\mathcal O_{Y_s}((q-1)\Delta_s+jL_s)\to\mathcal O_{Y_s}$.

By Frobenius duality each map is multiplication by a section of
\[
 (1-q)K_{Y_s}-(q-1)\Delta_s-jL_s\sim(h-j)L_s
\]
followed by the Frobenius trace. For $0\le j\le h$ the pairing
$(f,g)\mapsto\operatorname{Tr}(fg)^q$ on $S_j\times S_{h-j}$
has left and right kernels $I_e^{\Delta_s}(jL_s)$ and
$I_e^{\Delta_s}((h-j)L_s)$, respectively. The $q$th power makes
it $k$-bilinear, so the quotients have equal dimension
\cite[Lemma~2.18 of the preprint]{r27}. Since $1$ splits,
$\dim_k(T_q)_h=\dim_k(T_q)_0=1$. For $j>h$ we have $S_{h-j}=0$
by ampleness, hence $(T_q)_j=0$. Generation in degree one gives
$r_q(\fm_s)=h$. By \eqref{eq:rq} and the Hilbert polynomial,
\[
 u_s=\frac{1}{r},\qquad e(\fm_s)=L_s^n=r^{d-1}W,\qquad
 e(\fm_s)u_s^d=\frac{W}{r}.
\]
Substituting in \eqref{eq:conealpha} and using
$\alpha_F(Y_s,\Delta_s)=r\alpha_F(Y_s,\Delta_s;L_s)$ gives
\[
 (1+\lambda)\frac{rV_s}{W}
 \le\bigl(1+\lambda\alpha_F(Y_s,\Delta_s)\bigr)^d.
\]
Taking $d$th roots and letting $p_s\to\infty$ for fixed $\lambda>0$
gives
\begin{equation}\label{eq:alphalimit}
 \liminf_{p_s\to\infty}\alpha_F(Y_s,\Delta_s)
 \ge\frac{\bigl((1+\lambda)\Theta\bigr)^{1/d}-1}{\lambda}.
\end{equation}

\pagebreak[3]
If $x=1$, the valuative criterion for $K$-semistability
\cite{BJ,LXZ} gives $\Theta=1$. Letting $\lambda\downarrow0$ yields
the bound $1/d$.

Suppose now that $x<1$. By Liu, Xu and Zhuang
\cite[Theorems~1.2 and~1.8]{LXZ}, $x$ is rational and there is an
effective $\Q$-divisor $D\sim_{\Q}-(K_Y+\Delta)$ such that
$(Y,\Delta')$ is $K$-semistable for $\Delta'=\Delta+(1-x)D$.
Since $K_Y+\Delta'\sim_{\Q}x(K_Y+\Delta)$, we may choose $r$
sufficiently divisible so that $r'=r/x$ is integral and the pairs
share a polarization
\[
 L\sim-r(K_Y+\Delta)\sim-r'(K_Y+\Delta').
\]
After spreading out, the cones have the same local ring and
$B_s\le B'_s$. Every splitting for $B'_s$ restricts to one for $B_s$,
so for each nonzero section $f$ of $bL_s$,
\[
 rb\,\fpt_{R_s,B_s}((f))\ge xr'b\,\fpt_{R_s,B'_s}((f)).
\]
Taking the infimum gives
$\alpha_F(Y_s,\Delta_s)\ge x\alpha_F(Y_s,\Delta'_s)$.
The semistable case gives the bound $x/d$, which descends to the
original base as above.

For sharpness take $(\Pj^n,(1-a)H)$ with $H$ a hyperplane and
$0<a\le1$ rational. By Example~\ref{ex:hyperplanes}, $x=da/(n+a)$.
As $L\sim r(n+a)H$, take $f$ with divisor $r(n+a)H_s$ in $|L_s|$.
At the generic point of the cone over $H_s$, the section has order
$r(n+a)$ and the boundary has coefficient $1-a$. Localizing a
splitting there gives $\fpt_{R_s,B_s}((f))\le a/(r(n+a))$.
Thus $\alpha_F(Y_s,\Delta_s)\le a/(n+a)=x/d$. Taking $a=nx/(d-x)$
gives every rational $x$ in $(0,1]$.
\end{proof}

\begin{corollary}\label{cor:globalsig}
In Theorem~\ref{thm:C} we have
\[
 \liminf_{p_s\to\infty}\sig(Y_s,\Delta_s)
 \ge\frac{2W}{(n+1)!}\left(\frac{x}{n+1}\right)^{n+1}.
\]
\end{corollary}
\begin{proof}
Each geometric fibre $Y_s$ is projective and integral, so its global
regular functions are constant. Since $(Y_s,\Delta_s)$ is globally
$F$-regular and $n\ge1$, \cite[Theorem~5.6 of the preprint]{r27} gives
\[
 \sig(Y_s,\Delta_s)\ge\frac{2W}{(n+1)!}\alpha_F(Y_s,\Delta_s)^{n+1}.
\]
The assertion follows from Theorem~\ref{thm:C}.
\end{proof}

\looseness=-1 Theorem~\ref{thm:C} and Corollary~\ref{cor:globalsig} imply the
uniform positivity asked for in \cite[Conjecture~C]{r35} and
\cite[Conjectures~3.5 and~3.6]{r25} on a dense open subset in all
sufficiently large characteristics. The bounds also hold over the finite residue fields.
By Corollary~\ref{cor:descent}, extension preserves the signature of
the cone and the threshold of each section. Allowing all geometric
sections can only decrease $\alpha_F$.

By Chevalley's theorem this open set has a closed point in every
sufficiently large residue characteristic. The same lower bounds
therefore hold for the lower limits, as $p\to\infty$, of the suprema
in \cite[Definition~3.3]{r25}.

\section{The volume ratio of a cone}\label{sec:ratio}

We use the notation of Theorem~\ref{thm:D} and work over \(\C\).
Li and Liu \cite[Proposition~6.5]{r23} bounded the volume ratio
from below in terms of a Ricci threshold in the quasi-regular orbifold
case. Zhuang \cite[Lemma~3.12 and Remark~3.13]{Zratio} gave two-sided
bounds in terms of the stability threshold of a polarized log Fano
cone. For our cones this threshold is \(x=\min\{1,\delta(Y,\Delta)\}\),
as noted just before his lemma. See also \cite[Lemma~2.18]{XZreeb}
for relative expected vanishing orders and \cite[Lemma~2.12]{XZcone}
for a comparison with the alpha invariant of the base.

Our lower bound improves \(x^d\) by \(d(1-x)x^{d-1}\). The best
constant in \(\Theta\le C_dx\) is \((d/(d-1))^{d-1}\), as one sees
by letting \(x\) tend to zero in Example~\ref{ex:hyperplanes}.

\subsection{Valuations on the cone}\label{subsec:ratio-val}
Put \(n=d-1\) and \(P=-(K_Y+\Delta)\), so \(L=rP\) and \(W=P^n\).
For a prime divisor \(E\) on a smooth projective birational model
\(\pi\colon Y'\to Y\), write
\[
 S(E)=\frac{1}{W}\int_0^\infty\vol(\pi^*P-zE)\,dz,
 \qquad \lambda_E=\frac{A_{Y,\Delta}(E)}{S(E)}.
\]
Thus \(S(E)>0\) and \(\delta(Y,\Delta)=\inf_E\lambda_E\) by the
valuative description of the stability threshold \cite{BJ,BLZ}.
For \(0\ne f_m\in H^0(Y,mL)\) let \(\ord_E(f_m)\) be the order of
vanishing of \(\pi^*f_m\) along \(E\). For \(t\ge0\) set
\[
 v_{E,t}\Bigl(\sum_m f_m\Bigr)
   =\min_{f_m\ne0}\left\{m+\frac{t}{rS(E)}\ord_E(f_m)\right\}.
\]

\begin{lemma}\label{lem:ratio-val}
The functions \(v_{E,t}\) define valuations centred at the vertex, and
\[
 A_{C,B}(v_{E,t})=\frac{1+t\lambda_E}{r},\qquad
 \nvol(o,C,B)=\inf_{E,\,t\ge0} A_{C,B}(v_{E,t})^d\vol(v_{E,t}).
\]
\end{lemma}

\begin{proof}
Write \(K_{Y'}+\Delta'=\pi^*(K_Y+\Delta)\).
Let \(p\colon Z\to Y'\) be the total space of \(\mathcal O_{Y'}(-\pi^*L)\),
\(Y'_0\) the zero section and \(\rho\colon Z\to C\) the induced map.
The blow-up calculation in Section~\ref{subsec:anticanonical} and pullback to \(Y'\) give
\[
 \rho^*(K_C+B)=K_Z+(1-1/r)Y'_0+p^*\Delta'.
\]
The reduced fibre over \(o\) is the zero section. At the generic
point of \(Y'_0\cap p^{-1}E\) the two divisors meet transversely.
A section of degree \(m\) pulls back to its local expression on \(Y'\)
times the \(m\)th power of the fibre coordinate. Thus for \(t>0\),
\(v_{E,t}\) is monomial in the two local equations with weights
\(1,t/(rS(E))\). The respective log discrepancies are
\(1/r,A_{Y,\Delta}(E)\), giving the first formula. At \(t=0\) we
recover the degree valuation.

By Blum, Liu and Zhou \cite[Lemma~4.12]{BLZ}, the infimum over
ideals in \eqref{eq:nvol} may be taken over homogeneous ideals
primary to the vertex. Here we use the grading torus, the square
of the vertex ideal as auxiliary ideal and twisting coefficient zero.
Fix such a homogeneous ideal \(\mathfrak a\) and a divisorial valuation
\(w\) computing \(\lct_{C,B}(\mathfrak a)\). Its centre is \(o\).

The restriction of \(w\) to \(\C(Y)\) is trivial or of the form
\(a\ord_E\), \(a>0\). Indeed, \(\C(C)\) is a rational function field
in one variable over \(\C(Y)\). The corresponding residue extension
has transcendence degree at most one, since algebraically independent
residues lift to algebraically independent elements. The residue field
of \(w\) has transcendence degree \(n\) over \(\C\). Thus a nontrivial
restriction is discrete with residue transcendence degree at least
\(n-1\), hence exactly \(n-1\) by Abhyankar's inequality. It is
therefore divisorial.

In the nontrivial case the centre on \(Z\) lies on the zero section
over the generic point of \(E\), so it is the generic point of
\(Y'_0\cap p^{-1}E\). Put
\(c=w(Y'_0)>0\). Then
\[
 \begin{aligned}
 w(f_m)&=cm+a\ord_E(f_m),\\
 A_{C,B}(w)&=A_{Z,Y'_0+p^{-1}E}(w)+c/r+aA_{Y,\Delta}(E)\\
 &\ge c/r+aA_{Y,\Delta}(E).
 \end{aligned}
\]
The inequality follows from log canonicity at the generic intersection.
For \(t=arS(E)/c\), the valuation \(c\,v_{E,t}\) agrees with \(w\)
on every homogeneous generator of \(\mathfrak a\) and has no larger
log discrepancy. It therefore computes the same threshold.
If the restriction is trivial, the centre on \(Z\) is the generic
point of the zero section and \(w\) is a multiple of the degree valuation.

In either case write \(v=v_{E,t}\). Since
\(\mathfrak a^k\subseteq \mathfrak a_{k v(\mathfrak a)}(v)\),
comparison of colengths gives
\[
 A_{C,B}(v)^d\vol(v)\le e(\mathfrak a)
 \left(\frac{A_{C,B}(v)}{v(\mathfrak a)}\right)^d
 =e(\mathfrak a)\lct_{C,B}(\mathfrak a)^d .
\]
Take the infimum over \(\mathfrak a\). The reverse inequality for
the two infima follows from \eqref{eq:nvol}.
\end{proof}

\subsection{Orders of sections}
Choose an admissible flag on \(Y'\) starting with \(E\) and ending at
a smooth point of \(E\). Let \(\Omega\subset\R^n\) be the corresponding
Okounkov body of \(\pi^*L\). For a point chosen uniformly in \(\Omega\)
let \(Z_E\) be its first coordinate divided by \(rS(E)\).
Li's volume formula \cite[(21)--(23) and \S9 of the preprint]{LiCone}
then takes the following form.

\begin{lemma}\label{lem:ratio-integral}
The random variable \(Z_E\) has mean one and support \([0,T]\) for
some \(T>0\). Moreover
\[
 \frac{\vol(v_{E,t})}{L^n}=\mathbb E(1+tZ_E)^{-d}.
\]
In particular,
\begin{equation}\label{eq:ratio-inf}
 \Theta=\inf_{E,\,t\ge0}(1+t\lambda_E)^d\,\mathbb E(1+tZ_E)^{-d}.
\end{equation}
\end{lemma}

\begin{proof}
By normality \(H^0(Y,mL)=H^0(Y',m\pi^*L)\). The flag valuation
has one-dimensional leaves, so in each degree \(m\ge1\) we can choose
a basis with distinct flag values. The first coordinates record the
orders along \(E\) with their multiplicities. Dividing the flag values
by \(m\) gives equidistribution in \(\Omega\) by
\cite[Theorem~2.1]{BJ}, cf.\ \cite{KK}. Here the complete series of
\(\pi^*L\) contains an ample series and we normalize the counting
measures to have mass one. The body has nonempty interior and its
least first coordinate is zero since \(L\) is base point free.
Convexity gives the assertion about the support.

For a uniformly chosen basis element \(f_m\), the variables
\(Z_m=\ord_E(f_m)/(mrS(E))\) are bounded by \(T\) and converge in
distribution to \(Z_E\). By \cite[Corollaries~3.6 and 3.9]{BJ},
\[
 \lim_{m\to\infty}\frac{\mathbb E\ord_E(f_m)}{m}
 =\frac{1}{L^n}\int_0^\infty\vol(\pi^*L-zE)\,dz=rS(E).
\]
Hence \(\mathbb E Z_E=1\).

Put \(h_m=\dim H^0(Y,mL)\). The filtration is homogeneous and the
basis is adapted to it in each degree. Thus for \(N\ge1\) integral,
\[
 \ell\bigl(\mathcal O_{C,o}/\mathfrak a_N(v_{E,t})\bigr)
 =1+\sum_{m=1}^{N-1} h_m\,\Pr\!\left(\frac mN(1+tZ_m)<1\right).
\]
For \(0<y<1\) and \(m=\lfloor Ny\rfloor\), the
probability tends to \(\Pr(y(1+tZ_E)<1)\). For \(t>0\) this follows
because every hyperplane has zero measure in \(\Omega\), and for \(t=0\)
the probability is one. Now \(h_m=L^n m^n/n!+O(m^{n-1})\). Multiplying
the sum by \(d!/(N^d L^n)\) and applying bounded convergence to the step
functions on the intervals \([m/N,(m+1)/N)\) gives
\[
 \frac{\vol(v_{E,t})}{L^n}
 = \int_0^1 d\, y^{d-1}\Pr\bigl(y(1+tZ_E)<1\bigr)\,dy
 = \mathbb E(1+tZ_E)^{-d}.
\]
The last equality follows by integrating first in \(y\). Since
\(L^n=r^nW\), Lemma~\ref{lem:ratio-val} gives \eqref{eq:ratio-inf}.
\end{proof}

\subsection{Two bounds for the integral}
The lower bound below also follows from the cap barycentre inequality
of Jin, Rubinstein and Tian \cite[Theorem~2.2]{JRT}. Both bounds have
a short proof by Brunn--Minkowski. For positive moments of vanishing
orders see Zhang \cite[Proposition~5.2]{Zhang}.

\begin{lemma}\label{lem:ratio-body}
Let \(Z\) be a nonconstant affine function of a uniformly distributed
point in an \(n\)-dimensional convex body. Suppose its minimum is zero
and its mean is one. For \(d=n+1\) and \(t\ge0\),
\[
 \left(1+\frac{dt}{n}\right)^{-n}
 \le \mathbb E(1+tZ)^{-d}\le (1+dt)^{-1}.
\]
\end{lemma}

\begin{proof}
Let \(T=\max Z\), \(F(z)=\Pr(Z\le z)\) and \(H(z)=1-F(z)\).
Apply Brunn--Minkowski to the parts of the body cut out by
\(Z\le z\) and \(Z\ge z\), respectively. Since \(Z\) is affine,
\(F^{1/n}\) and \(H^{1/n}\) are concave on \([0,T]\).
Comparison with their chords gives
\[
 (1-z/T)^n\le H(z)\le 1-(z/T)^n\qquad (0\le z\le T).
\]
Integration gives \(d/n\le T\le d\), since \(\int_0^T H(z)\,dz=1\).

On \([0,d]\) compare these functions with
\[
 F_0(z)=\min\{nz/d,1\}^n,\qquad H_0(z)=(1-z/d)^n.
\]
Extend \(F\) by one and \(H\) by zero beyond \(T\).
Since \(\int_0^d(1-F_0)=\int_0^d H_0=1\), both \(F-F_0\) and
\(H-H_0\) have integral zero. Each can change sign
only from positive to negative. For the first difference, the function
\(F^{1/n}-nz/d\) is concave on \([0,d/n]\) and vanishes at zero.
Its quotient by \(z\) is therefore nonincreasing for \(z>0\) in this
interval. Beyond \(d/n\) we have \(F\le F_0\). The same argument applies
to \(H^{1/n}-(1-z/d)\) on \([0,T]\), and \(H=0\) beyond \(T\).

Let \(f(z)=(1+tz)^{-d}\). The function \(-f'\) is nonincreasing, so
its integral against either difference is nonnegative. Indeed one may
subtract from \(-f'\) its value at a point separating the two signs.
Integration by parts gives
\[
 \mathbb E f(Z)=f(d)+\int_0^d(-f')F\,dz
               =f(0)-\int_0^d(-f')H\,dz .
\]
It follows that
\[
 \int_0^d f(z)\,dF_0(z)
 \le \mathbb E f(Z)
 \le -\int_0^d f(z)\,dH_0(z).
\]
Differentiating \((u/(a+bu))^n\) gives
\[
 \int_0^h\frac{nu^{n-1}}{h^n(a+bu)^d}\,du
 =\frac{1}{a(a+bh)^n}
 \qquad (h>0,\ a>0,\ a+bh>0).
\]
For \(F_0\) take \(u=z\) and \((a,b,h)=(1,t,d/n)\). For \(H_0\)
take \(u=d-z\) and \((a,b,h)=(1+dt,-t,d)\). The two integrals are
\((1+dt/n)^{-n}\) and \((1+dt)^{-1}\), respectively.
\end{proof}

\begin{proof}[Proof of Theorem~\ref{thm:D}]
Since \(\lambda_E\ge x\), Lemmas~\ref{lem:ratio-integral}
and~\ref{lem:ratio-body} give
\[
 \Theta\ge\min_{t\ge0}\frac{(1+tx)^d}{(1+dt/n)^n}
     =(d-nx)x^n .
\]
The logarithmic derivative has the sign of \(x-1+xt/n\), so the
minimum occurs at \(t=n(1-x)/x\).

If \(x<1\), take a sequence of divisors with \(\lambda_E\to x\).
For each fixed \(t\) the same lemmas give
\[
 \Theta\le\frac{(1+tx)^d}{1+dt}.
\]
The logarithmic derivative now has
the sign of \(x-1+nxt\). At \(t=(1-x)/(nx)\) we obtain
\(\Theta\le x((d-x)/n)^n\). For \(x=1\) take \(t=0\).
The following examples give equality in each bound.
\end{proof}

\begin{example}\label{ex:hyperplanes}
Let \(Y=\Pj^n\), let \(H_1,\ldots,H_d\) be the coordinate hyperplanes,
and take
\[
 \Delta=(1-a)\sum_{i=1}^k H_i,\qquad
 0<a\le1,\quad a\in\Q,\quad 1\le k\le n,\qquad b=d-k+ka.
\]
Then \(P\sim_{\Q} bH_1\) and
\[
 x=\delta(Y,\Delta)=\frac{da}{b},\qquad
 \Theta=\frac{d^d a^k}{b^d}.
\]

Indeed \((Y,\sum_{i=1}^k H_i)\) is log canonical, so
\(A_{Y,\Delta}\ge aA_{Y,0}\). Also
\(S_{Y,\Delta}=(b/d)S_{Y,0}\). As \(\delta(\Pj^n)=1\)
by \cite[Corollary~7.16]{BJ}, we get \(\delta(Y,\Delta)\ge da/b\).
Equality follows by taking \(H_1\), for which \(S(H_1)=b/d\).

The section ring is the \(M\)th Veronese subring of a polynomial
ring in \(d\) variables, where \(M=rb\). Its exponents are the
nonnegative lattice points with \(\sum_i\beta_i\equiv0\pmod M\).
The minimizing valuation is invariant under the diagonal torus
\cite[Corollary~1.2]{XZ}. Each weight space is spanned by one monomial,
so the valuation is monomial, with value \(\sum_i w_i\beta_i\) on
the monomial of exponent \(\beta\), where \(w_i>0\). The exponent
lattice has index \(M\) in \(\Z^d\). Counting its points in the simplex
\(\sum_i w_i\beta_i<N\), \(\beta_i\ge0\), gives volume \(1/(M\prod_i w_i)\).

Put \(a_i=a\) for \(i\le k\) and \(a_i=1\) otherwise.
The coordinate functionals are primitive on the exponent lattice
since \(d\ge2\). Choose an integer \(m>0\) such that
\(\eta=m(a_1,\ldots,a_d)\) belongs to this lattice.
For the toric canonical divisor we have
\(-m(K_C+B)=\divi(\chi^\eta)\).
On a smooth toric subdivision the log discrepancy of a primitive
ray \(u\) is therefore \(\langle\eta,u\rangle/m\).
By linearity on each cone, \(A_{C,B}(w)=\sum_i a_i w_i\).
Thus the arithmetic--geometric mean inequality gives
\[
 \nvol(o,C,B)=\min_{w_i>0}
     \frac{(\sum_i a_i w_i)^d}{M\prod_i w_i}=\frac{d^d a^k}{M}.
\]
The minimum occurs when the \(a_iw_i\) are equal. Since \(W=b^n\),
this proves the formula for \(\Theta\). Substitution gives equality in
the lower bound for \(k=n\) and the upper bound for \(k=1\).
For any prescribed rational \(0<x\le1\) take
\(a=x(d-k)/(d-kx)\).

For \(k=1\) the same numerical example occurs in Zhuang's toric
calculation \cite[Remark~3.13]{Zratio}. On \(\mathbb A^d\) the Reeb
weights \((a,1,\ldots,1)\) give \(x=da/(d-1+a)\) and volume ratio
\(d^d a/(d-1+a)^d\). Here both bounds are attained on ordinary cones
with rational boundary.
\end{example}

\subsection{The quadratic estimate}

\begin{corollary}\label{cor:quad}
Under the assumptions of Theorem~\ref{thm:D},
\begin{equation}\label{eq:quadratic}
 \frac{d}{2(d-1)}(1-x)^2
 \le 1-\Theta\le
 \frac{d(d-1)}2(1-x)^2 .
\end{equation}
Both constants are optimal for each fixed \(d\). If \(d=2\),
then \(\Theta=x(2-x)\).
\end{corollary}

\begin{proof}
Write \(n=d-1\), \(y=1-x\). The lower and upper bounds for \(\Theta\)
are \(L(y)=(1+ny)(1-y)^n\) and \(U(y)=(1-y)(1+y/n)^n\).
Differentiation gives
\[
 \begin{aligned}
 1-U(y)&=\frac dn\int_0^y s(1+s/n)^{n-1}\,ds,\\
 1-L(y)&=dn\int_0^y s(1-s)^{n-1}\,ds .
 \end{aligned}
\]
Since \(1-U(y)\le1-\Theta\le1-L(y)\), comparison with
\(\int_0^y s\,ds\) gives \eqref{eq:quadratic}. For \(n=1\)
both comparisons are equalities. In Example~\ref{ex:hyperplanes}
take \(k=1\) and \(k=n\), respectively, and let \(a\) increase to
one through rational values. Dividing by \(y^2\) gives the two
constants in the limit.
\end{proof}

Since \(\sig(Y_s,\Delta_s)=r\sig(R_s,B_s)\), Corollary~\ref{cor:B}
at the vertex gives
\[
 \liminf_{p_s\to\infty}\sig(Y_s,\Delta_s)\ge\frac{W\Theta}{d!\,d^d}.
\]
Combining this with Theorem~\ref{thm:D} and
Corollary~\ref{cor:globalsig}, we obtain
\[
 \liminf_{p_s\to\infty}\sig(Y_s,\Delta_s)
 \ge\frac{W x^{d-1}}{d!\,d^d}
     \max\{d-(d-1)x,\,2x\}.
\]
The estimate from the cone is stronger for \(x<d/(d+1)\).

\section{Cones over smooth cubic fourfolds}\label{sec:cubic}

Let \(Y=(F=0)\subset\Pj^5_k\) be a smooth cubic fourfold over an
algebraically closed field of characteristic \(p>0\). Put
\(S=k[x_1,\ldots,x_6]\), \(\mathfrak n=(x_1,\ldots,x_6)\) and
\(R_F=(S/(F))_{\mathfrak n}\), with maximal ideal \(\fm\).

\subsection{Uniform convergence for cubic cones}

Let \(H\) be the hyperplane class.
Since \((Y,H)\) is a smooth del Pezzo variety of degree three,
\(Y\) is globally \(F\)-regular for \(p\ge3\) by
\cite[Theorem~B]{KT}. See also \cite[Proposition~4.26]{KTY} for
\(F\)-splitting of cubics. We give a direct proof on the cone.

\begin{lemma}\label{lem:cubic}
The ring \(R_F\) is \(F\)-pure for \(p\ge3\). In any characteristic
in which \(R_F\) is \(F\)-pure, it is strongly \(F\)-regular and
\(r_q(\fm)=3(q-1)\) for every \(q=p^e>1\). In particular
\(\fpt(\fm)=3\) and \(e(\fm)\fpt(\fm)^5=729\).
\end{lemma}

\begin{proof}
The ideals \(K_q\) are defined without assuming strong \(F\)-regularity.
For \(z\in R_F\) clear a unit denominator and take a polynomial
lift \(g\). Fedder's criterion \cite{r10} gives
\[
 z\notin K_q \quad\Longleftrightarrow\quad
 gF^{q-1}\notin\mathfrak n^{[q]}.
\]
Indeed, \(((F^q):F)=(F^{q-1})\), so the ambient Frobenius trace
applied to multiples of \(F^{q-1}\) induces all maps at level \(q\)
\cite[Remark~2.10]{r8}. Clearing a unit does not affect either test.

Every nonzero homogeneous element of \(D_q=S/\mathfrak n^{[q]}\)
has a monomial multiple spanning the socle. Indeed, choose a term
\(x^\alpha\) with nonzero coefficient and multiply by
\(\prod_i x_i^{q-1-\alpha_i}\). All other terms vanish, leaving a nonzero multiple of
\(\prod_i x_i^{q-1}\).

Suppose \(p\ge3\). We adapt the argument of Bhatt and Singh
\cite[Lemmas~3.1--3.3]{BS}. Put
\[
 J=(F,\partial F/\partial x_1,\ldots,\partial F/\partial x_6).
\]
We keep \(F\) among the generators since Euler's identity does
not recover it in characteristic three. Smoothness of \(Y\) makes
\(J\) primary to \(\mathfrak n\). Modulo \(F\), five general linear
combinations of the partial derivatives form a system of parameters.
Indeed, at each step we can avoid the finitely many minimal primes
of positive dimension since \(k\) is infinite. Together with \(F\)
these quadrics form a regular sequence in \(S\). The quotient has
Hilbert series \((1+z+z^2)(1+z)^5\), so \(\mathfrak n^8\subseteq J\).

If \(F^{p-1}=0\) in \(D_p\), let \(j\le p-1\) be the least positive
integer with \(F^j=0\). The partial derivatives act on \(D_p\)
since they kill every \(x_i^p\). Differentiating \(F^j=0\) and using
\(p\nmid j\) gives \(JF^{j-1}=0\). Yet the monomial carrying
\(F^{j-1}\ne0\) to the socle has degree
\[
 6(p-1)-3(j-1)\ge3p\ge9,
\]
so it belongs to \(\mathfrak n^8\). This contradiction proves
\(F\)-purity by Fedder's criterion.

Now assume \(F\)-purity in any characteristic. Since Frobenius is
finite, \(1\) splits at every level. Thus \(F^{q-1}\) is nonzero
in \(D_q\) and has degree \(3(q-1)\). Its complementary monomial
has the same degree, and every element of \(\mathfrak n^{3(q-1)+1}\)
annihilates it. The criterion gives \(r_q(\fm)=3(q-1)\).

Put \(P'=\bigcap_q K_q\). Every Cartier map preserves \(P'\),
since a splitting of the image of \(z\in P'\) would split \(z\)
by composition. This property localizes since Frobenius is finite.
Off the vertex the local rings are regular and hence strongly
\(F\)-regular. If \(0\ne z\in P'\), it stays nonzero in each of
these rings, where some map sends it to \(1\). Thus \(P'\) contains
a power of \(\fm\), contradicting \(r_q(\fm)=3(q-1)\) for large \(q\).
Hence \(P'=0\), which proves strong \(F\)-regularity. Now apply
Lemma~\ref{lem:rq} and \(e(\fm)=3\). For \(\fpt(\fm)=3\) see also
\cite[Theorem~5.2]{r8}, since the \(a\)-invariant is \(-3\).
\end{proof}

The bound on the characteristic is sharp. In characteristic two
the Fermat cubic \(\sum_i x_i^3=0\) is smooth, but its equation lies
in \(\mathfrak n^{[2]}\), so its cone is not \(F\)-pure.

\begin{proof}[Proof of Theorem~\ref{thm:E}, first assertion and \textup{(1)}]
For \(p\ge3\), Lemma~\ref{lem:cubic} gives strong \(F\)-regularity
and testing \(\fm\) gives \(\Fvol(R_F)\le729\).

Let \(U\) parametrize smooth cubics in the affine space of forms
over \(\Z[1/2]\). The universal cone is a relative effective Cartier
divisor in affine space, flat over \(U\) with trivial relative
dualizing sheaf by adjunction. Its fibres are geometrically integral
and normal, singular only at the vertex. Over \(\C\) blowing up the
vertex resolves the cone with a single exceptional divisor of log
discrepancy three. Thus the complex germs are klt, all of normalized
volume \(729\) as computed in the introduction. Every cubic over
\(\overline{\F}_p\) is defined over a finite field, so
Lemma~\ref{lem:uniform} gives uniform convergence over \(\overline{\F}_p\).

For general \(k\) a failure of the lower bound is detected at one
Frobenius level. Fix \(\epsilon>0\) and take \(p\) large enough that
\(\Fvol(R_F)>729-\epsilon/2\) over \(\overline{\F}_p\). If an
\(\fm\)-primary ideal \(I\) over \(k\) satisfied
\(e(I)t(I)^5<729-\epsilon/2\), then by \eqref{eq:rq} we could choose
\(q\) with
\[
 e(I)\left(\frac{r_q(I)+5}{q}\right)^5<729-\epsilon/2.
\]
Choose \(N\) with \(\fm^N\subseteq I\) and generate \(I\) by
\(\fm^N\) and polynomial lifts of generators modulo \(\fm^N\).
Spread these polynomials and \(F\) over a finitely generated
\(\overline{\F}_p\)-subalgebra of \(k\). After shrinking the base,
the cubic stays smooth and the multiplicity is constant by the
reduction argument in Lemma~\ref{lem:fixed}. For \(a=r_q(I)+1\),
the inclusion \(I^a\subseteq K_q\) persists under specialization,
since by Fedder's criterion it amounts to the vanishing of the
coefficients of \(gF^{q-1}\) modulo \(\mathfrak n^{[q]}\) for
finitely many generators \(g\) of \(I^a\).
At a closed point \eqref{eq:upperrq} bounds the
specialized threshold by \((a+4)/q\), contradicting the lower bound
over \(\overline{\F}_p\). Thus \(\Fvol(R_F)\ge729-\epsilon/2\)
uniformly.

The section ring criterion gives global \(F\)-regularity of \(Y\).
Since \(-K_Y\sim3H\), the scaling
rule in Section~\ref{subsec:sections} gives
\(\alpha_F(Y,0;H)=3\alpha_F(Y)\). With \(u=e(\fm)=3\), inequality
\eqref{eq:conealpha} becomes
\[
 (1+\lambda)\frac{\Fvol(R_F)}{729}
 \le \bigl(1+\lambda\alpha_F(Y)\bigr)^5 .
\]
Choose \(\lambda>0\) so small that
\(\bigl((1+\lambda)^{1/5}-1\bigr)/\lambda>1/5-\epsilon\).
Keeping this \(\lambda\) fixed, uniform convergence of the volume ratio
to one gives the required bound.
\end{proof}

\subsection{Comparing two filtrations}

Let \((R,B)\) be a strongly \(F\)-regular pair with rational boundary
and admissible levels as in Section~\ref{subsec:splittingideals}.
Assume \(G=\gr_{\fm}R\) is a domain and put
\[
 u=t(\fm),\qquad M=e(\fm)u^d,\qquad
 \kappa_d=\frac12\left(\frac{d}{d+2}\right)^d .
\]
For an \(\fm\)-primary ideal \(I\) write \(b=\ord_{\fm}I\),
\(t=t(I)\) and \(E=e(I)t^d\). Since \(I\subseteq\fm^b\),
we have \(t\le t(\fm^b)=u/b\). We compare the filtrations by
powers of \(I\) and \(\fm\) to bound the difference between these
thresholds when \(M\) is close to \(V\).
For the associated density, see \cite[\S3.9]{DT-density}.

\begin{proposition}\label{prop:gap}
If \(E\le M\), then
\begin{equation}\label{eq:cubicgap}
 \kappa_d M\left(1-\frac{bt}{u}\right)^2\le E+M-2V .
\end{equation}
\end{proposition}

\begin{proof}
Filter \(G_j=\fm^j/\fm^{j+1}\) by
\[
 C_{\ell,j}=\operatorname{im}\bigl(I^\ell\cap\fm^j\longrightarrow G_j\bigr),
 \qquad \ell=0,1,\ldots .
\]
For \(h_j=\dim_k G_j\), define \(w_{j,1}\ge\cdots\ge w_{j,h_j}\)
by listing \(\ell/t\) with multiplicity
\(\dim C_{\ell,j}-\dim C_{\ell+1,j}\). Thus
\(\#\{i:w_{j,i}\ge\ell/t\}=\dim C_{\ell,j}\).
Choose \(D_0\) with
\(\fm^{D_0}\subseteq I\). Then
\(\fm^{D_0\ell}\subseteq I^\ell\subseteq\fm^{b\ell}\) gives
\[
 \frac{\lfloor j/D_0\rfloor}{t}\le w_{j,i}\le\frac{j}{bt}.
\]
For \(P>0\) define
\[
 X_P(j,i)=(P-j/u)_+,\qquad Y_P(j,i)=(P-w_{j,i})_+,\qquad
 a_+=\max\{a,0\}.
\]
These vectors have finite support, and their Euclidean norms satisfy
\begin{equation}\label{eq:cubicnorms}
 \lim_{P\to\infty}\frac{\gamma_d}{P^{d+2}}\|X_P\|^2=M,\qquad
 \lim_{P\to\infty}\frac{\gamma_d}{P^{d+2}}\|Y_P\|^2=E .
\end{equation}
Indeed, for \(a>0\) and \(m=\lceil ta\rceil\),
\[
 \#\{i:w_{j,i}<a\}=\dim_k(G_j/C_{m,j})
 =\dim_k\bigl(\gr_{\fm}(R/I^m)\bigr)_j .
\]
Summing over \(j\) gives \(\ell(R/I^m)\). The analogous count for
\(j/u<a\) gives \(\ell(R/\fm^{\lceil ua\rceil})\). Integration as in
\eqref{eq:integralHS} proves \eqref{eq:cubicnorms}.

For an admissible \(q\) take \(P=q^{1-1/(2d)}\). We claim that
\begin{equation}\label{eq:cubicmidpoint}
 A_q\le\frac{\gamma_d}{P^{d+2}}
 \left\|\frac{X_P+Y_P}{2}\right\|^2 .
\end{equation}
Choose \(N\) with
\(\fm^N\subseteq K_q\cap\fm^{\lceil uP\rceil}\cap I^{\lceil tP\rceil}\).
Take a basis of \(R/\fm^N\) adapted to the filtrations by powers of
\(\fm\) and \(I\). In degree \(j<N\) the rescaled weights, truncated
at \(P\), occur in pairs
\[
 \bigl(\min\{j/u,P\},\min\{w_{j,i},P\}\bigr).
\]
Indeed, for \(\ell\le\lceil tP\rceil\) the intersection of the
images of \(I^\ell\) and \(\fm^j\) in \(R/\fm^N\) still maps onto
\(C_{\ell,j}\) since \(\fm^N\subseteq I^\ell\). For \(j\ge N\)
both vectors vanish.

Select a subset mapping to a basis of \(T_q\) and give each image
the mean of the two truncated weights of its lift. This basis need
not be adapted to the induced filtrations. For any nonzero product
of basis elements in \(T_q\), the product of their lifts lies outside
\(K_q\) and belongs modulo \(K_q\) to the power of each ideal given
by the sum of the corresponding exponents. Lemma~\ref{lem:rq} bounds
each sum of rescaled weights by \(q-1\). Truncation and averaging
preserve this bound, so the weights are feasible. Their squared
distances from \(P\) contribute precisely the terms of the squared
norm in \eqref{eq:cubicmidpoint} indexed by the selected lifts.
The remaining terms are nonnegative, proving the claim.
The parallelogram identity, \eqref{eq:limitA} and \eqref{eq:cubicnorms}
now give
\begin{equation}\label{eq:cubicdistance}
 E+M-2V\ge\frac12\limsup_{q\to\infty}
 \frac{\gamma_d}{P^{d+2}}\|X_P-Y_P\|^2 .
\end{equation}

To bound this distance from below, take \(g\in I\) of order \(b\)
with initial form \(g^*\in G_b\). Since \(G\) is a domain,
multiplication by \((g^*)^k\) embeds \(C_{\ell,j}\) into
\(C_{\ell+k,j+bk}\). Ordering the weights gives
\[
 h_{j+bk}\ge h_j,\qquad
 w_{j+bk,i}\ge w_{j,i}+k/t \quad (1\le i\le h_j).
\]
On the indices \((j+bk,i)\) with \(j\ge0\) and \(1\le i\le h_j\),
\(X_P\) has norm \(\|X_{P-bk/u}\|\) and \(Y_P\) has norm at most
\(\|Y_{P-k/t}\|\). Thus for \(0\le k<tP\),
\[
 \|X_P-Y_P\|\ge \|X_{P-bk/u}\|-\|Y_{P-k/t}\|.
\]
Both parameters on the right are positive since \(bt\le u\).
Put \(\rho=1-bt/u\), \(m=(d+2)/2\) and \(k=\lfloor atP\rfloor\)
with \(0<a<1\). By \eqref{eq:cubicnorms} and \(E\le M\),
\[
 \begin{aligned}
 \liminf_{P\to\infty}\frac{\sqrt{\gamma_d}}{P^m}\|X_P-Y_P\|
 &\ge \sqrt M(1-a+a\rho)^m-\sqrt E(1-a)^m\\
 &\ge \sqrt M\,ma(1-a)^{m-1}\rho .
 \end{aligned}
\]
The last step uses convexity of \(s^m\) at \(s=1-a\). Taking
\(a=1/m\) gives
\[
 \frac12\bigl(ma(1-a)^{m-1}\bigr)^2
 =\frac12(1-1/m)^{2m-2}=\kappa_d .
\]
Squaring the lower bound and applying \eqref{eq:cubicdistance}
proves \eqref{eq:cubicgap}.
\end{proof}

\subsection{Ideals of bounded order}

\begin{corollary}\label{cor:gap}
If \(\overline I=\fm^b\), then \(E=M\).
If \(\overline I\ne\fm^b\) and \(E\le M\), then
\[
 1-\left(1+\frac{1}{e(\fm)b^d}\right)^{-1/d}
 \le 1-\frac{bt}{u}
 \le \left(\frac{2(M-V)}{\kappa_d M}\right)^{1/2}.
\]
In particular, if
\begin{equation}\label{eq:order-test}
 \frac{2(M-V)}{\kappa_d M}<
 \left[1-\left(1+\frac{1}{e(\fm)b_0^d}\right)^{-1/d}\right]^2 ,
\end{equation}
then every \(I\) of order \(b\le b_0\) satisfies \(E\ge M\),
with equality precisely when \(\overline I=\fm^b\).
\end{corollary}

\begin{proof}
If \(\overline I=\fm^b\), then \(I\) is a reduction of \(\fm^b\),
so \(E=e(\fm)b^d(u/b)^d=M\) by Lemma~\ref{lem:rq}.
Suppose now that \(\overline I\ne\fm^b\). Since \(G\) is a domain,
\(\fm\)-adic order is additive on products of nonzero elements and
extends to a valuation of the fraction field. Thus \(\fm^b\) is
integrally closed. The ring is formally equidimensional by excellence
and normality, so Rees's multiplicity theorem
\cite[Theorem~11.3.1]{r15} gives
\(e(I)>e(\fm^b)\), whence \(e(I)\ge e(\fm)b^d+1\).
Now \(E\le M\) gives \((bt/u)^d\le e(\fm)b^d/e(I)\), proving
the left inequality. The right follows from Proposition~\ref{prop:gap}.
Since the left side decreases with \(b\), \eqref{eq:order-test}
rules out \(E\le M\) for \(b\le b_0\) unless \(\overline I=\fm^b\).
\end{proof}

\begin{proof}[Proof of Theorem~\ref{thm:E}(2)]
Here \(G=S/(F)\) is a domain, \(d=5\), \(e(\fm)=3\) and \(M=729\)
for \(p\ge3\) by Lemma~\ref{lem:cubic}. For fixed \(b_0\) the right
side of \eqref{eq:order-test} is a positive constant. By part~(1)
the left side tends to zero uniformly in \(F\) and \(k\).
Corollary~\ref{cor:gap} proves the assertion.
\end{proof}

\subsection{A criterion for \texorpdfstring{$K$}{K}-semistability}

For the anticanonical cone of Section~\ref{subsec:anticanonical},
put \(M=W/r\) and retain the notation \(L,r,d,W\) of the introduction.
Before choosing \(b_0\), fix a dense open \(U\) on which
Theorems~\ref{thm:A} and~\ref{thm:approx} hold and \(p_s\nmid r\).
In particular, \eqref{eq:ratio} holds on \(U\).

\begin{proposition}\label{prop:criterion}
The pair \((Y,\Delta)\) is \(K\)-semistable if and only if for every
integer \(b_0\ge1\) there exists \(p_0(b_0)\) such that on every
geometric closed fibre over \(s\in U\) with \(p_s>p_0(b_0)\), every \(\fm_s\)-primary
ideal \(I\) of order \(b=\ord_{\fm_s}I\le b_0\) satisfies
\[
 e(I)\fpt_{R_s,B_s}(I)^d\ge \frac{W}{r}.
\]
In the semistable case we may choose \(p_0(b_0)\) so that equality
holds precisely when \(\overline I=\fm_s^b\).
\end{proposition}

\begin{proof}
The associated graded ring is the section ring, hence a domain.
By Section~\ref{subsec:anticanonical}, \(e(\fm_s)=r^{d-1}W\) and
\(e(\fm_s)u_s^d=M\). If \((Y,\Delta)\) is \(K\)-semistable, then
\(V_s\to M\) by \eqref{eq:ratio}. For each fixed \(b_0\) the right
side of \eqref{eq:order-test} is a positive constant, so
Corollary~\ref{cor:gap} gives both assertions for large \(p_s\).
As \(b_0\to\infty\) this constant tends to zero, so the argument
gives no single bound on \(p_s\) for all orders.

Conversely, fix \(D\ge1\). Every ideal in the definition of \(V_{D,s}\)
has order at most \(D\), since \(\fm_s^D\ne\fm_s^{D+1}\). Taking
\(b_0=D\) gives \(V_{D,s}\ge M\) for \(p_s>p_0(D)\).
By Theorem~\ref{thm:approx},
\(\liminf_{p_s\to\infty}V_s\ge M-CD^{-1/(d+1)}\).
Let \(D\to\infty\). Since \(V_s\le M\), the result follows from
\eqref{eq:ratio}.
\end{proof}

\end{document}